\documentclass[11pt,reqno]{amsart}
\usepackage{amsmath,amssymb,txfonts}
\usepackage{microtype,xcolor}
\usepackage[shortlabels]{enumitem}
\usepackage{booktabs,needspace}
\usepackage{cite}
\usepackage[hypertexnames=false,hidelinks]{hyperref}
\usepackage{comment}

\hypersetup{pdftitle={Bridging the gap between computational and theoretical dynamics: the Axiom A case},pdfauthor={Suzanne Boyd and Christian Wolf}}

\newtheorem{theorem}{Theorem}[section]
\newtheorem{proposition}[theorem]{Proposition}
\newtheorem{corollary}[theorem]{Corollary}
\newtheorem{lemma}[theorem]{Lemma}
\theoremstyle{definition}
\newtheorem{definition}[theorem]{Definition}
\newtheorem{algorithm}[theorem]{Algorithm}
\newtheorem{example}[theorem]{Example}
\newtheorem{remark}[theorem]{Remark}
\numberwithin{equation}{section}

\newcommand{\R}{\mathbb R}
\newcommand{\N}{\mathbb N}
\newcommand{\Q}{\mathbb Q}
\newcommand{\Z}{\mathbb Z}
\newcommand{\T}{\mathbb T}
\newcommand{\CR}{\mathcal R}
\newcommand{\AAc}{\mathcal A}
\newcommand{\BB}{\mathcal B}

\newcommand{\Om}{\Omega}
\newcommand{\eps}{\varepsilon}
\newcommand{\cl}[1]{\overline{#1}}
\newcommand{\inte}{\operatorname{int}}
\newcommand{\inv}{\operatorname{Inv}}
\newcommand{\Fix}{\operatorname{Fix}}
\newcommand{\Per}{\operatorname{Per}}
\newcommand{\dist}{\operatorname{dist}}
\newcommand{\diam}{\operatorname{diam}}
\newcommand{\id}{\operatorname{id}}
\newcommand{\Diff}{\operatorname{Diff}}
\newcommand{\bfstep}[1]{\smallskip\noindent\textbf{#1.}\enspace}

\setlist[enumerate]{leftmargin=*,itemsep=2pt,topsep=4pt}
\begin{document}

\title[Computational and theoretical dynamics]{Bridging the gap between computational and theoretical dynamics: the case of Axiom A diffeomorphisms}

\author[S. Boyd]{Suzanne Boyd}
\address{Department of Mathematical Sciences, 
University of Wisconsin--Milwaukee,
PO Box 413, Milwaukee, WI 53201, USA}
\email{sboyd@uwm.edu}

\author[C. Wolf]{Christian Wolf}
\address{Department of Mathematics and Statistics, 
Mississippi State University,
Starkville, MS 39759, USA}
\email{cwolf@math.msstate.edu}

\date{\today}



\begin{abstract}
We bridge the gap between computational and theoretical dynamics by giving a computational counterpart to Smale's spectral decomposition theorem for $C^1$ Axiom A diffeomorphisms $f$ of compact Riemannian manifolds satisfying the no cycles condition. We show that the non-wandering set is computable relative to an oracle for $f$ alone. On the other hand, even for smooth diffeomorphisms of the circle, the number of basic sets cannot be computed uniformly from this oracle. Given in addition an oracle for $Df$, we compute the number of basic sets, determine their dynamical types and compute each basic set and its cyclic decomposition. We require neither isolating neighborhoods nor a priori bounds on the number of basic sets or the hyperbolicity constants. If cycles are allowed, even the non-wandering set cannot be computed uniformly from both oracles. Combining box chain models with a finite test for hyperbolicity, we show that the class under consideration is the largest semi-decidable subclass of the Axiom A diffeomorphisms. We also establish lower semi-computability of the corresponding locus in computable families. The same construction yields a computational version of the shadowing lemma. For each basic set we compute a Lipschitz shadowing bound and, given an oracle for a sufficiently accurate pseudo-orbit, the initial point of the shadowing orbit.
\end{abstract}
\maketitle

\section{Introduction}\label{sec:intro}

\subsection{Motivation}

Computer experiments have provided a wealth of information about the dynamics of particular classes of dynamical systems. For example, the numerical computation of invariant manifolds has led to a much better understanding of the geometry of chaotic invariant sets and the mechanisms responsible for their creation. We refer in particular to the work of Hinke M. Osinga and her coauthors \cite{HKOS,CKO} and to Osinga's recent plenary lecture \emph{`Fingerprints' of wild chaos} \cite{OsingaFoCM} at the Foundations of Computational Mathematics conference in Vienna in July 2026.

On the other hand, an extensive theory has been developed describing the dynamical properties of systems satisfying certain hypotheses. One of the most successful examples is the theory of uniformly hyperbolic dynamical systems, originating in the fundamental work of Anosov, Smale, Sinai and Bowen \cite{Anosov,Smale,Sinai,BowenMarkov,BowenBook}. To what extent can the information provided by this theory be obtained by a computer for a given dynamical system? For instance, Smale's spectral decomposition theorem asserts that the non-wandering set of an Axiom A diffeomorphism is a finite disjoint union of basic sets. Can one determine their number? Can one compute each of these sets individually and determine its dynamical type? The purpose of this paper is to bridge the gap between these two approaches by developing a computational counterpart to the classical theory of Axiom A diffeomorphisms satisfying the no cycles condition.

Suppose, for example, that a computer calculation for a diffeomorphism of a surface produces two disjoint collections of boxes, each containing saddle periodic points. How does one decide whether these periodic points belong to the same basic set? One could increase the precision of the calculation, compute additional periodic points and follow their stable and unstable manifolds. Even if one knows a priori that the map is Axiom A, one does not know how many basic sets there are or how close two of them may be. Thus finer approximations alone do not provide an obvious stopping rule.

In Theorem~\ref{thm:one} we answer these questions for $C^1$ Axiom A diffeomorphisms of compact Riemannian manifolds
satisfying the no cycles condition. Given oracles for $f$ and $Df$, we compute the entire spectral decomposition of $f$. In particular, we distinguish basic sets having the same stable dimension, period and dynamical type, see Example~\ref{ex:torus}. We do not require any a priori information about the number, location or mutual separation of the basic sets.

How much information about $f$ is needed to carry out these computations? We show that an oracle for $f$ alone
suffices to compute the non-wandering set. On the other hand, the number of basic sets cannot be computed uniformly from this oracle (Proposition~\ref{prop:oracle}). In fact, we construct a family of smooth Axiom A diffeomorphisms $g_h$ of the circle satisfying the no cycles condition such that $g_h\to g_0$ in the $C^0$ topology as $h\to0^+$. Each $g_h$ with $h>0$ has four basic sets, while $g_0$ has only two.

A variety of techniques have been developed for the rigorous numerical study of invariant sets. These include subdivision methods \cite{DJ,DellnitzHohmann}, symbolic images and computations of chain recurrent sets \cite{Osip,HruskaModels}, as well as computer-assisted proofs of hyperbolicity \cite{HruskaHyp,Arai,Zgl}.

The question of when such a computation is guaranteed to terminate is central to the study of computability in dynamical systems. Roughly speaking, a compact set is computable if a Turing machine (a computer program for our purposes) can produce a finite set of points approximating it to any prescribed accuracy. A particularly well-studied class of examples is given by the Julia sets of rational maps of the Riemann sphere. While hyperbolic Julia sets are computable in polynomial time per pixel relative to an oracle for the coefficients \cite{Brav,Ret}, there exist quadratic polynomials with computable coefficients whose Julia sets are non-computable \cite{BY,BYbook}. Computability questions have also been studied for invariant measures \cite{GHR,BBRY}, hyperbolic systems and attractors \cite{GBZ,GRZ}, rotation sets \cite{BSW}, topological pressure \cite{BDSWY} and equilibrium states \cite{BHLZ}. We refer to \cite{BurrWolf} for a survey.

In our previous work we studied the computability of dynamically defined sets for polynomial maps of $\mathbb C$, polynomial skew products of $\mathbb C^2$ and polynomial diffeomorphisms of $\mathbb C^2$ \cite{BWpoly,BWskew,BWhenon}.  These settings have additional structure.  For an Axiom A polynomial skew product, the invariant foliation by vertical lines allows one to distinguish types of saddle sets by expansion and contraction in the base and in the fibers, see \cite{Jonsson,DeMarco,BWskew}. For a hyperbolic complex H\'enon map, the closure of the saddle periodic points is the Julia set \cite{Bedford,BWhenon}. In addition, due to the polynomial nature of these maps, it is straightforward to compute the periodic points of any given period. {For a general diffeomorphism the stable dimension of a basic set need not determine its dynamical type. For instance, a basic set of saddle type may itself be an attractor.}  Moreover, it is not immediately clear how to compute the periodic points from an oracle for the diffeomorphism $f$.

A second issue concerns the relation between chain recurrence and non-wandering points. The box chain construction approximates the chain recurrent set. For the skew products considered in \cite{BWskew} this set coincides with the non-wandering set under the Axiom A assumption. For a diffeomorphism of a compact manifold one has to take into account the possibility of cycles among the basic sets. A point on a connecting orbit in a cycle can be chain
recurrent and wandering. {One might therefore ask whether a different construction would allow us to dispense with the no cycles condition. In Proposition~\ref{prop:cycles-omega} we show that even on the two-sphere there is no uniform algorithm which, given oracles for $f$ and $Df$, computes the non-wandering set of an arbitrary Axiom A diffeomorphism.}

{The computation of the individual basic sets also leads to a quantitative version of the shadowing lemma (Theorem~\ref{thm:four}). In particular, for each basic set we obtain an explicit formula for the allowable error $\delta$ as a function of the prescribed shadowing accuracy $\epsilon$.}

\subsection{Statement of the results}

Let $M$ be a compact Riemannian manifold of dimension $m\geq 1$ without boundary, with the computable structure described in Section~\ref{sec:prelim}. Let $f\colon M\to M$ be a $C^1$ diffeomorphism. Throughout, $f$
is given by an oracle $\psi=(\psi_f,\psi_{Df})$ as specified in Section~\ref{sub:man}. We denote by $\Om_f$, $\CR_f$
and $\Per(f)$ the non-wandering set, the chain recurrent set and the set of periodic points of $f$, respectively. Recall that $f$ is Axiom A if $\Om_f$ is hyperbolic and the periodic points are dense in $\Om_f$. In this case Smale's spectral decomposition gives 
\begin{equation}\label{eq:spectral}
              \Om_f=\Lambda_1\ \dot\cup\ \cdots\ \dot\cup\ \Lambda_l,
\end{equation}
where the $\Lambda_i$ are pairwise disjoint compact invariant sets on each of which $f$ is topologically transitive. These sets are called the \emph{basic sets} of $f$. We write
\[
 \AAc(M)=\{f\in\Diff^1(M): f\text{ is Axiom A and satisfies
 the no cycles condition}\}.
\]
For $f\in\AAc(M)$ we have $\CR_f=\Om_f=\cl{\Per(f)}$. Let $s_i=\dim E^s|_{\Lambda_i}$ and
$u_i=m-s_i$. For $0\leq s\leq m$ put
\begin{equation}\label{eq:indices}
        X_s(f)=\bigcup_{s_i=s}\Lambda_i,\qquad
        J_{\rm sad}(f)=\bigcup_{s=1}^{m-1} X_s(f).
\end{equation}
Thus $X_m$ is the union of the attracting periodic orbits, $X_0$ is the union of the repelling periodic orbits and $J_{\rm sad}$ is the closure of the saddle periodic points. Any of these sets may be empty. We use the stable dimension in our indexing.

Our first main result is the following.
\begin{theorem}\label{thm:one}
Let $f\in\AAc(M)$ be given by the oracle $\psi$. Then $\CR_f=\Om_f$ is computable relative to $\psi_f$ alone.
Moreover, uniformly in $\psi=(\psi_f,\psi_{Df})$, one can compute the number $l$ of basic sets and each $\Lambda_i$ in
\eqref{eq:spectral}. For each $i$ one can
\begin{enumerate}[(i)]
\item determine $s_i$ and $u_i$,
\item decide whether $\Lambda_i$ is a periodic orbit and, if so, compute its least period,
\item decide whether $\Lambda_i$ is an attractor and whether it is a repeller, and
\item compute its period $d_i$ and the $d_i$ cyclically permuted compact sets on which $f^{d_i}$ is topologically mixing.
\end{enumerate}
In particular, the emptiness of each of the sets in \eqref{eq:indices} is decidable and every nonempty such set is
computable relative to $\psi$.
\end{theorem}

The set $J_{\rm sad}$ plays the role of the Julia set in \cite[Theorem~1.1]{BWhenon}.  {Here we also compute the individual basic sets whose union is $J_{\rm sad}$.} For a given input oracle the machine first fixes the ordering in \eqref{eq:spectral}. Thus, on input $\psi,i,N$, it outputs an ideal set $\Xi_{N,i}$ with $d_H(\Xi_{N,i},\Lambda_i)\leq 2^{-N}$, using the same labeling at every accuracy. In Corollary~\ref{cor:computable} we discuss the case of a computable $f$.

To answer our initial question, suppose that in addition to $\psi$ we are given an oracle for a periodic point $p$. We determine the basic set containing $p$ by verifying that $d_M(p,\Lambda_j)>0$ for $l-1$ of the indices $j$. We can thus decide whether two given periodic points belong to the same basic set.

For the computation of $\CR_f$ alone there is a particularly simple stopping criterion. We approximate $\CR_f$ from the outside by a decreasing sequence of finite unions of boxes. {Independently, we approximate the sets of fixed points of $f^j$ for increasing values of $j$. We stop once sufficiently small balls about the approximating points cover the boxes. This can be done using $\psi_f$ alone, see Proposition~\ref{prop:stop}.} To distinguish the
basic sets we also use derivative information to verify hyperbolicity on the finite graph models. {This leads to the following semi-decidability result.}

\begin{theorem}\label{thm:two}
Membership in $\AAc(M)$ is semi-decidable. More precisely, there is an oracle Turing machine which, given a $C^1$
diffeomorphism $f$ of $M$ by the oracle $\psi=(\psi_f,\psi_{Df})$, halts if and only if $f$ is Axiom A and satisfies the no cycles condition.
\end{theorem}

{Theorem~\ref{thm:two} is optimal in the following sense. By a result of Aoki and Hayashi \cite{Aoki,Hayashi}, $\AAc(M)$ is the $C^1$ interior of the set of diffeomorphisms for which every periodic point is hyperbolic. Since every periodic point of an Axiom A diffeomorphism is hyperbolic, it follows that}
\[
 {\AAc(M)=\inte_{C^1}\{f\in\Diff^1(M): f\text{ is Axiom A}\}.}
\]
{Any property which is semi-decidable from $\psi$ is $C^1$ open, see Section~\ref{sub:cycles}. Thus $\AAc(M)$ is the largest subclass of the Axiom A diffeomorphisms for which membership is semi-decidable.}

{Using symbolic images, Osipenko \cite[Theorems~1, 7 and~8]{Osipenko2003} gave a test for hyperbolicity on the chain recurrent set which succeeds after finitely many subdivisions precisely when $f\in\AAc(M)$. Related box-chain constructions and computer-assisted hyperbolicity tests were developed for complex H\'enon maps by the first author in \cite{HruskaModels,HruskaHyp} and subsequently extended in our work \cite{BWskew,BWhenon}. Our proof uses a different test which can be carried out uniformly relative to $\psi$.}

To prove Theorem~\ref{thm:two} we introduce coordinates on the boxes of a graph approximating the dynamics near $\CR_f$.  For each edge, we use the stable coordinates at its initial box and the unstable coordinates at its terminal box. {A finite collection of strict inequalities gives rise, for each bi-infinite path in the graph, to a contraction on a space of bi-infinite sequences. Its fixed point determines a true orbit following the prescribed path.}
In particular, every closed walk gives a periodic point. The converse statement needed here is that every periodic orbit has a closed walk of the \emph{same} length. We use both statements in the computation of the cyclic decomposition. {Thus the inequalities used to verify hyperbolicity also enter into the computation of the spectral decomposition. The corresponding contraction estimates give the shadowing constants in Theorem~\ref{thm:four}.}

We next consider families of diffeomorphisms. Let $P\subset\R^b$ be an effectively open set and let $(f_a)_{a\in P}$ be a family of $C^1$ diffeomorphisms for which $(a,x)\mapsto f_a(x)$ is computable as a map into $M$ and the local derivative matrices in \eqref{eq:deriv} are jointly computable in the parameter and the coordinate variable. In
particular, an oracle for $a$ gives an oracle $\psi$ for $f_a$.
Set
\begin{equation}\label{eq:locus}
                \AAc_P=\{a\in P:f_a\in\AAc(M)\}.
\end{equation}
\begin{theorem}\label{thm:three} The locus $\AAc_P$ is lower semi-computable, uniformly in the family. In particular, there is a Turing machine which enumerates ideal open balls whose union is $\AAc_P$. If the family is given relative to an oracle, so is the enumeration.
\end{theorem}

We give a direct enumeration extending the approach of \cite[Algorithm~4.1]{BWskew}. Each ball comes with a fixed finite collection of graphs and strict inequalities which work throughout its closure. In general, a finite stage of the enumeration gives no estimate of the size of the part of $\AAc_P$ which has yet to be detected. {If we drop the no cycles condition, the Axiom A locus need not even be open. We give a computable one-parameter family with this property in Proposition~\ref{prop:cycles-family}.}

{The shadowing lemma is one of the fundamental results in the theory of hyperbolic dynamical systems. It explains why a numerically computed orbit with sufficiently small errors at each step can stay close to a true orbit, possibly with a different initial point. To apply the lemma to a given map one needs quantitative information. Given $\epsilon>0$, how small must the error at each step be to guarantee that a pseudo-orbit in a basic set is $\epsilon$-shadowed by a true orbit in the same set? Can one also compute the initial point of the shadowing orbit? In \cite[Section~1.2]{BWhenon} we raised the first question for hyperbolic sets of saddle type.} {Our next result answers both questions for all basic sets of diffeomorphisms in $\AAc(M)$.}

\Needspace{9\baselineskip}
\begin{theorem}[Computable quantitative shadowing lemma]
\label{thm:four}
Let $f\in\AAc(M)$ be given by the oracle $\psi=(\psi_f,\psi_{Df})$ and let $\Lambda=\Lambda_i$ be a basic set in \eqref{eq:spectral}. Uniformly in $\psi$ and $i$, one can compute positive rational numbers $L$ and $\delta_0$ with the following property. If $0<\delta\leq\delta_0$ and $(x_n)_{n\in\Z}$ is a $\delta$-pseudo-orbit in $\Lambda$, there is a unique $y\in\Lambda$ such that
\begin{equation}\label{eq:shadow-bound}
             \sup_{n\in\Z}d_M(f^n(y),x_n)\leq L\delta .
\end{equation}
The point $y$ is computable relative to $\psi$ and an oracle for $(x_n)_{n\in\Z}$. If $x_{n+p}=x_n$ for all $n\in\Z$, then $f^p(y)=y$.
\end{theorem}

In particular, for any $\epsilon>0$ we may take
\begin{equation}\label{eq:shadow-intro}
           \delta(\epsilon)=\min\{\delta_0,\epsilon/(2L)\}.
\end{equation}
The dependence on $\epsilon$ is linear for all sufficiently small $\epsilon$. We give the formula for $L$ and $\delta_0$ in Section~\ref{sub:shadow}. The constants work simultaneously for all pseudo-orbits in the given basic set, independently of the period in the periodic case. If we are given an isolating neighborhood of an individual
basic set as a finite union of coordinate boxes whose individual interiors cover the basic set, we can compute the set and the corresponding shadowing constants even in the presence of cycles, see Proposition~\ref{prop:isolated}.

The proofs of our four main results use only the continuity of the derivative and the effective $C^1$ data. In particular, no adapted metric, hyperbolicity constant or shadowing constant is required as input. We make no assertion concerning the running time of the algorithms.

The paper is organized as follows. In Section~\ref{sec:prelim} we introduce the required notions from computability and hyperbolic dynamics. Section~\ref{sec:boxes} gives the box chain construction and the algorithm for $\CR_f$. In Sections~\ref{sec:hyper} and~\ref{sec:test} we establish the hyperbolicity test and prove Theorem~\ref{thm:two}. We prove Theorems~\ref{thm:one} and~\ref{thm:four} in Section~\ref{sec:types}. In Section~\ref{sec:parameters} we prove
Theorem~\ref{thm:three} and discuss {examples and the role of the no cycles condition.} Appendix~\ref{sec:app} is devoted to the computation of periodic points in a more general setting.

\section{Preliminaries and background}\label{sec:prelim}

\subsection{Computability}\label{sec:comp}

We use the notation of \cite{BWskew,BWhenon}. We give the definitions needed in this paper and refer to
\cite{Weihrauch,BHW,BYbook,Pauly,BurrWolf} for further details. We denote the output of a Turing machine $T$ on input $x$ by $T(x)$. All finite data are represented in binary. We write $\mathbb D=\{a/2^j:a\in\Z,\ j\geq 0\}$ for the dyadic rationals.

\begin{definition}
An \emph{oracle} for $x\in\R^k$ is a function $\phi\colon\N\to\Q^k$ such that $\|\phi(n)-x\|<2^{-n}$ for all $n\in\N$. The point $x$ is \emph{computable} if there is a Turing machine $T$ such that $n\mapsto T(n)$ is an oracle for $x$.
\end{definition}

On $\R^k$ we use the $L^\infty$ norm $\|x\|=\max_{1\leq j\leq k}|x_j|$ unless otherwise indicated. We write $\|\cdot\|_e$ for the Euclidean norm. Replacing $\Q^k$ by $\mathbb D^k$ gives the same computable points.

\begin{definition}\label{def:metric}
Let $(X,d_X)$ be a separable metric space and let $S_X=\{s_i:i\in\N\}$ be a countable dense subset of $X$. We say
that $(X,d_X,S_X)$ is a \emph{computable metric space} if there is a Turing machine $T$ which, on input $i,j,n$, outputs a rational number $T(i,j,n)$ satisfying
\[
                 |d_X(s_i,s_j)-T(i,j,n)|<2^{-n}.
\]
The points of $S_X$ are called the \emph{ideal points} of $X$. An oracle for $x\in X$ is a function $\phi\colon\N\to\N$ such that $d_X(x,s_{\phi(n)})<2^{-n}$. As above, $x$ is computable if it has a computable oracle.
\end{definition}

If $S_Y=\{t_i:i\in\N\}$ is the ideal set of a second computable metric space $(Y,d_Y,S_Y)$ and $D\subset X$, a function
$g\colon D\to Y$ is \emph{computable} if for every $x\in D$ and every oracle $\phi$ for $x$ a single machine $T$ satisfies
\[
                    d_Y(t_{T(\phi,n)},g(x))<2^{-n}.
\]
Neither $x$ nor $\phi$ is required to be computable. If $T$ also has access to an oracle $\psi$, we speak of computability \emph{relative to} $\psi$ and write $T(\psi,\phi,n)$. Uniformity means that the same machine works for every admissible input and every choice of its oracles.

\begin{definition}
We denote by $B(x,\delta)$ and $\overline B(x,\delta)$ the open and closed $\delta$-balls about $x$, respectively, and put $N(A,\delta)=\{x:d(x,A)<\delta\}$. An \emph{ideal ball} has center in $S_X$ and radius $2^{-j}$ for some $j\in\Z$. An open set $U$ is \emph{lower semi-computable}, or \emph{effectively open}, if a Turing machine enumerates ideal open balls whose union equals $U$. The enumeration may be empty, finite or infinite. A property is \emph{semi-decidable} if there is a machine which halts precisely on the inputs having the property.
\end{definition}

For example, if $a$ and $b$ are computable real numbers, $a<b$ is semi-decidable: sufficiently accurate rational approximations eventually verify it when it holds, but the search need not terminate when $a\geq b$. A parallel search over countably many such tests is implemented by running the first $j$ tests for $j$ steps at stage $j$. In particular, we do not wait for a comparison of equal real numbers to terminate.

\begin{definition}
A computable metric space $(X,d_X,S_X)$ is \emph{recursively precompact} if there is a Turing machine $T$ which, on input $n$, outputs a finite set of indices $T(n)$ with $X=\bigcup_{i\in T(n)}B(s_i,2^{-n})$. If in addition $X$ is compact, we say that $X$ is \emph{recursively compact}.
\end{definition}

\noindent\textit{Computability of sets.}
For nonempty compact sets $A,B\subset X$ define
\[
 d_H(A,B)=\max\left\{\max_{x\in A}d(x,B),\ \max_{y\in B}d(y,A)\right\},
 \qquad d(x,B)=\min_{y\in B}d_X(x,y).
\]
Following \cite{BWskew}, a compact set $\Psi_n$ is a $2^{-n}$-\emph{approximation} of $C$ if $d_H(C,\Psi_n)\leq 2^{-n}$. Write $\mathcal C=\mathcal C(X)$ for the space of nonempty compact subsets of $X$. For $X=\R^k$ we denote by $S_{\mathcal C}$ the nonempty finite unions of closed ideal balls in the $L^\infty$ metric with centers in $\mathbb D^k$. We call such balls \emph{boxes}. On a manifold we use the corresponding boxes in coordinate charts,
as described below.

\begin{definition}\label{def:compact}
A nonempty compact set $C$ is \emph{computable} if a Turing machine $T$ on input $N$ outputs an ideal set $\Xi_N$ with
\begin{equation}\label{eq:output}
                   d_H(C,\Xi_N)\leq 2^{-N}.
\end{equation}
In a general computable metric space we take finite nonempty subsets of $S_X$ as ideal sets. For the Euclidean and manifold presentations used here this yields an equivalent definition. We report the empty set separately.
\end{definition}

For the Euclidean case the equivalence follows by replacing a finite set by small boxes about its points, or a finite union of boxes by a sufficiently fine grid. For the manifold case we give the verification in Section~\ref{sub:man}. We will use several elementary facts concerning compact sets, see also \cite{GHR,Pauly}.

\Needspace{6\baselineskip}
\begin{lemma}\label{lem:compact}
Let $X$ be a computable metric space.
\begin{enumerate}[(i)]
\item Suppose $X$ is recursively compact. Given an effectively open set $U$, the condition $X\subset U$ is semi-decidable.  The same holds for a closed subset $K\subset X$ whose complement is effectively open, since one can test $K\subset U$ by testing whether $U\cup(X\setminus K)$ covers $X$.
\item If $C$ is a nonempty computable compact set and $g$ is computable on an effectively open neighborhood of $C$, then $g(C)$ is computable. In particular, the maximum and minimum of a computable real-valued function on $C$ are computable.
\item For a nonempty compact set $K$, suppose one can semi-decide both $K\subset U$ for effectively open $U$ and $K\cap B\ne\varnothing$ for ideal open balls $B$. Then $K$ is computable.
\end{enumerate}
\end{lemma}
\begin{proof}
For (i), for each $n$ and each finite initial portion of the enumeration of $U$, try to put every ball in the $2^{-n}$-cover of $X$ strictly inside some enumerated ball. For centers $s_i,t$ and radii $2^{-n},r$ use the test $d_X(s_i,t)+2^{-n}<r$. A finite subcover and compactness give a uniform positive margin at sufficiently fine scales. For $K$ adjoin $X\setminus K$ to $U$.

For (ii), a machine computing $g$ reads only finitely many values of an input oracle to produce a given output. Enumerating the halting finite computations gives open sets of inputs on which the corresponding error bound holds. Indeed, each finite list of answers imposes finitely many open ball conditions from Definition~\ref{def:metric}. Their intersection can be enumerated by ideal balls with strict margins. Restrict to the domain of $g$. This also proves that preimages of effectively open sets are effectively open. A finite subcover of $C$ by such neighborhoods can be found from \eqref{eq:output}, using enlarged balls about the approximating ideal points. Search in parallel over finite candidate subcovers, requiring also that each selected open ball meet $C$. This last test is effective since $d(x,C)$ is computable with error at most the Hausdorff error in \eqref{eq:output}, in addition to the error in $x$. The associated outputs form the required finite approximation of $g(C)$. Maxima and minima follow by approximating the compact image in $\R$.

For (iii), search for finitely many open ideal balls of radius $2^{-N-1}$ which cover $K$ and each of which meets $K$.
Compactness gives such a family. Its centers give a $2^{-N-1}$-approximation of $K$.
\end{proof}

The same arguments apply to finite products and relative to any fixed oracles. We will frequently verify a strict inequality on a compact domain by testing whether the strict inequality defines an open cover of that domain. With only the information in (i) about $K$ we can perform this test, even though we may be unable to compute an extremum on $K$.

\subsection{Computability on manifolds}\label{sub:man}

A computable presentation of the metric space underlying a manifold does not by itself specify how to compute a tangent map. In particular, the algorithms below need to evaluate derivatives in overlapping coordinate charts and compare the resulting local matrices. We give the precise compatibility assumptions used here. For related notions of computability on topological manifolds see \cite{AC,IS}.

\begin{definition}\label{def:man}
A \emph{computable compact Riemannian manifold} in this paper is a compact smooth Riemannian manifold $M$ without boundary with the following data.
\begin{enumerate}[(i)]
\item $(M,d_M,S_M)$ is a recursively compact computable metric space. On each connected component $d_M$ is the Riemannian distance. In the disconnected case we use a compatible computable metric separating the components.
\item There is an effective atlas of smooth charts $\kappa_\alpha\colon U_\alpha\to V_\alpha\subset\R^m$ with
effectively open domains and ranges, computable charts and inverse charts, and computably $C^1$ transition maps. All these data are uniform in the indices of the charts.
\item The coefficients of the Riemannian metric in these charts are computable functions.
\end{enumerate}
\end{definition}

A \emph{coordinate box} is a set $B=\kappa_\alpha^{-1}(Q)$, where $Q$ is a closed ideal box compactly contained in $V_\alpha$. We keep the chart and $Q$ as part of the description of $B$.  Consequently, two boxes that describe the same subset of $M$ may still be treated as different labeled boxes in the graph construction. The set $\inte B$ is effectively open. By Lemma~\ref{lem:compact}, $B$ is computable by finite sets of ideal points in $M$. In particular, its diameter is computable, by maximizing $d_M$ on $B\times B$. Conversely, for an ideal point $p$ and $\delta>0$ rational, search for a coordinate box containing $p$ in its interior and having diameter less than $\delta$. The search terminates since the inverse charts are continuous. Thus, with one extra step of precision, finite sets of ideal points and finite unions of coordinate boxes can be used interchangeably in \eqref{eq:output}. We take the latter unions as $S_{\mathcal C}(M)$. Their Hausdorff distances are computable by finite approximations, so $(\mathcal C(M),d_H,S_{\mathcal C}(M))$ is a computable metric space. This choice avoids any assumption about the computability of the boundary of a geodesic ball.

\noindent\textit{Oracles for $f$ and $Df$.}
We denote the combined oracle by $\psi=(\psi_f,\psi_{Df})$. The first oracle approximates $f(x)$ from an oracle for $x$. The second approximates the derivative of a local coordinate expression of $f$, namely the matrices
\begin{equation}\label{eq:deriv}
 D(\kappa_\beta\circ f\circ\kappa_\alpha^{-1})(z),\qquad
 z\in\kappa_\alpha(U_\alpha\cap f^{-1}U_\beta),
\end{equation}
uniformly in $\alpha,\beta$. More precisely, $\psi_f$ and $\psi_{Df}$ are functions on the natural numbers accessed by fixed oracle Turing machines. Given any oracle $\phi$ for $x$, the first machine outputs an index $T(\psi_f,\phi,n)$ satisfying
\[
       d_M\big(s_{T(\psi_f,\phi,n)},f(x)\big)<2^{-n}.
\]
The second uses $\psi_{Df}$ and an arbitrary oracle for $z$ to approximate \eqref{eq:deriv} to error $2^{-n}$. As in
Lemma~\ref{lem:compact}, the finite queries to the point oracle can be followed in a simulation relative to $\psi$. Equivalently for our algorithms one may supply evaluations on ideal points together with a modulus of continuity for $f$ and moduli on compact coordinate boxes for \eqref{eq:deriv}. A modulus $\mu$ for $g$ specifies that
\[
           d_X(x,y)<2^{-\mu(n)}
           \quad\Longrightarrow\quad d_Y(g(x),g(y))<2^{-n}.
\]
A modulus tells the algorithm how accurately an input must be known to obtain a prescribed accuracy in the output. To evaluate at $x$, use an ideal input within $2^{-\mu(n+1)}$ and an evaluation error less than $2^{-n-1}$. Locally one first finds a box in the open domain containing the input in its interior. Conversely, on a computable compact box a modulus can be found from evaluation on arbitrary oracles, by taking a finite cover by open sets of small oscillation as in the proof of Lemma~\ref{lem:compact} and finding a positive Lebesgue number by a strict cover test.

\begin{lemma}\label{lem:inverse}
For a diffeomorphism $f$ as above, $f^j$ and $Df^j$ are computable relative to $\psi$, uniformly in $j\in\Z$.
\end{lemma}

\begin{proof}
For $j>0$ use composition and the chain rule, choosing intermediate charts by open membership tests. For $y\in M$ the complement of the singleton $\{f^{-1}y\}$ is the effectively open set $\{x:d_M(f(x),y)>0\}$ relative to $\psi$ and an oracle for $y$. Search for an ideal ball of radius $2^{-n}$ which, together with this complement, covers $M$. Its center approximates $f^{-1}y$. In the appropriate charts $D_yf^{-1}=(D_{f^{-1}y}f)^{-1}$. Inversion is computable on invertible matrices by the adjugate formula and a search for a positive lower bound on the absolute value of the determinant.
\end{proof}

\subsection{Computable diffeomorphisms}\label{sub:computable}

We distinguish between computability of $f$ as a map of metric spaces and computability of $f$ as a $C^1$ map. In the latter case both $\psi_f$ and $\psi_{Df}$ can be implemented by Turing machines.

\begin{corollary}\label{cor:computable}
If $f\in\AAc(M)$ is computably $C^1$, all the conclusions of Theorem~\ref{thm:one} hold without an oracle, uniformly in programs for $f$ and $Df$. For each fixed $f\in\AAc(M)$ which is computable on points, the same sets are computable without an oracle. The computation of the complete list of basic sets from $\psi_f$ alone is nonuniform, {as shown in
Proposition~\ref{prop:oracle}.}
\end{corollary}

\begin{proof}
For the first assertion replace the calls to the two oracles by calls to the corresponding programs. For the second assertion, Proposition~\ref{prop:stop} gives the computability of $\Om_f=\CR_f$ from a program for $f$ alone. By Proposition~\ref{prop:mix} the cyclic components $K_1,\ldots,K_t$ of all the basic sets form a finite partition of $\Om_f$ into pairwise disjoint compact sets. Choose pairwise disjoint open neighborhoods $U_j$ of $K_j$, each a finite union of interiors of coordinate boxes. For an effectively open set $V$ and an ideal open ball $B$ we have
\begin{align*}
 K_j\subset V
 &\quad\Longleftrightarrow\quad
 \Om_f\subset V\cup\bigcup_{i\ne j}U_i,\\
 K_j\cap B\ne\varnothing
 &\quad\Longleftrightarrow\quad
 \Om_f\cap (U_j\cap B)\ne\varnothing .
\end{align*}
Both conditions on the right are semi-decidable since $\Om_f$ is computable. Hence each $K_j$ is computable by Lemma~\ref{lem:compact}(iii). For the fixed $f$ the descriptions of the $U_j$, the grouping of the $K_j$ into basic sets and the stable dimensions of the basic sets can be included in a program. Taking finite unions gives the basic sets and the nonempty sets in \eqref{eq:indices}.
\end{proof}

\noindent\textit{Computability of the derivative.}
For each fixed $C^{1+\eps}$ diffeomorphism $f$, $0<\eps\leq 1$, computability of $f$ on points implies computability of $Df$. This implication is uniform given effective local H\"older bounds for $Df$ with positive exponents.

\begin{proof}
Cover $M$ by the interiors of finitely many coordinate boxes whose slightly larger boxes are each mapped into a single chart. Use smooth charts of the given atlas. Write $F$ for one of the resulting coordinate expressions of $f$. On the larger box there are a rational $0<\beta\leq\eps$ and a positive integer $H$ such that $\|DF(z)-DF(w)\|_{\rm sup}\leq H\|z-w\|^\beta$, where $\|\cdot\|_{\rm sup}$ is the induced operator norm. Hence, for the $j$th coordinate vector $e_j$ and $h>0$ sufficiently small,
\[
 \left\|\frac{F(z+he_j)-F(z)}{h}-DF(z)e_j\right\|
 \leq \frac{H}{1+\beta}h^\beta .
\]
Choose $h$ dyadic making the right hand side less than half the allowed error per column and evaluate the difference quotient to the remaining accuracy. The transition derivatives give \eqref{eq:deriv} in any other pair of charts.  For a fixed $f$, the finitely many boxes and local H\"older bounds can be included in a program, even though these bounds cannot be obtained uniformly from an evaluation oracle alone. When these bounds are supplied as additional input, the construction is uniform.
\end{proof}

\subsection{Hyperbolicity and chain recurrence}\label{sub:dynamics}
We recall some basic facts from hyperbolic dynamics, see, e.g., \cite{Smale,BowenBook,Robinson}. A compact invariant set $K$ is \emph{hyperbolic} if there is a continuous splitting $T_KM=E^s\oplus E^u$ with $D_xf(E^s_x)=E^s_{f(x)}$ and $D_xf(E^u_x)=E^u_{f(x)}$, and constants $C\geq 1$ and $0<\lambda<1$ such that for $n\geq 0$
\begin{equation}\label{eq:hyp}
 \|D_x f^n v^s\|_{f^n(x)}\leq C\lambda^n\|v^s\|_x,\qquad
 \|D_x f^{-n}v^u\|_{f^{-n}(x)}\leq C\lambda^n\|v^u\|_x .
\end{equation}
Here $v^s\in E_x^s$, $v^u\in E_x^u$ and $\|\cdot\|_x$ is the Riemannian norm. Either subspace may be zero. A periodic point $p$ of least period $k$ is hyperbolic if $D_pf^k$ has no eigenvalue of modulus one. It is a sink, a source or a saddle according as all, none or some but not all of the eigenvalues have modulus less than one. We count eigenvalues with algebraic multiplicity.

For a compact neighborhood $K$ write $\inv(K,f)=\bigcap_{j\in\Z}f^j(K)$. An invariant compact set $\Lambda$ is \emph{locally maximal} if $\Lambda=\inv(K,f)\subset\inte K$ for some $K$. It is an \emph{attractor} if $f(K)\subset\inte K$ and $\Lambda=\bigcap_{n\geq 0} f^n(K)$ for a compact neighborhood $K$, and a \emph{repeller} if it is an attractor for $f^{-1}$. We allow $K=M$. A restriction $f|_\Lambda$ is \emph{topologically transitive} if for any two nonempty relatively open sets $U,V$ in $\Lambda$, $f^n(U)\cap V\ne\varnothing$ for some $n\geq1$. It is \emph{topologically mixing} if this holds for every sufficiently large $n$. The stable dimension is locally constant on a hyperbolic set, hence constant on each transitive component.

A point $x$ is non-wandering if for every neighborhood $U$ of $x$ there exists $n\geq1$ with $f^n(U)\cap U\ne\varnothing$. A $\delta$-\emph{chain} from $x$ to $y$ is a sequence
$x=x_0,\ldots,x_k=y$, $k\geq1$, such that $d_M(f(x_j),x_{j+1})<\delta$ for $0\leq j<k$. 
We call a chain with $x=y$ a closed $\delta$-pseudo-orbit. A bi-infinite $\delta$-pseudo-orbit in $\Lambda$ is a sequence $(x_n)_{n\in\Z}$ in $\Lambda$ with $d_M(f(x_n),x_{n+1})<\delta$ for every $n\in\Z$. We say that $y$ \emph{$\epsilon$-shadows} this sequence if $d_M(f^n(y),x_n)<\epsilon$ for every $n\in\Z$. Let $\CR_\delta$ denote the set of points on closed $\delta$-pseudo-orbits. Then
\[
        \cl{\Per(f)}\subset\Om_f\subset\CR_f
          =\bigcap_{\delta>0}\CR_\delta .
\]
Indeed, a return from a sufficiently small neighborhood to itself gives a chain by replacing the initial and terminal points by $x$. Both $\Om_f$ and $\CR_f$ are closed and invariant. For $\CR_f$, closedness follows by the same replacement at the endpoints, and invariance follows by applying $f$ and $f^{-1}$ to sufficiently accurate chains. Two points of $\CR_f$ belong to the same \emph{chain component} if there are $\delta$-chains in both directions for every $\delta>0$, see \cite{Conley}. The box graphs constructed in Section~\ref{sec:boxes} approximate this relation by grouping boxes joined by directed paths in both directions.

For an Axiom A diffeomorphism consider the spectral decomposition \eqref{eq:spectral}. We recall its proof in
Section~\ref{sec:test} in a form useful for the algorithms. Put
\[
 W^s(\Lambda)=\{x:d_M(f^n x,\Lambda)\to 0\text{ as } n\to\infty\},
 \qquad W^u(\Lambda)=W^s_{f^{-1}}(\Lambda).
\]
We draw an arrow $\Lambda_i\to\Lambda_j$ if $(W^u(\Lambda_i)\cap W^s(\Lambda_j))\setminus\Om_f\ne\varnothing$. Thus an arrow records an orbit that approaches $\Lambda_i$ in backward time and $\Lambda_j$ in forward time, but does not lie in the non-wandering set. The \emph{no cycles condition} excludes a directed cycle of such connections. In particular we never count an orbit within a basic set as a connection. For background on the role of cycles in $\Om$-stability see \cite{SmaleOmega,Newhouse,PalisOmega,Fisher}. The time-one map of the flow in \cite[Section~3, Example~3, Figure 3a]{Newhouse} has two saddle points joined in a cycle and a finite non-wandering set.

\begin{proposition}\label{prop:cycles}
For an Axiom A diffeomorphism, $\CR_f=\Om_f$ if and only if the no cycles condition holds.
\end{proposition}

\begin{proof}
By Shub \cite[Corollary~8.24 and the subsequent remark]{Shub}, an Axiom A diffeomorphism satisfies the no cycles condition if and only if its chain recurrent set is hyperbolic. Moreover, in this case $\CR_f=\Om_f$. Conversely, if $\CR_f=\Om_f$, then $\CR_f$ is hyperbolic by the Axiom A assumption and hence $f$ satisfies the no cycles condition.
\end{proof}

\section{Computable box chain approximations}\label{sec:boxes}

\subsection{The box chain recurrent model}

In this section we adapt the construction in \cite[Section~3.1]{BWskew} to a compact manifold. For the corresponding computability problems for polynomials in one complex variable and complex H\'enon maps see \cite{BWpoly,BWhenon}. Compactness eliminates the need to compute an escape radius. There are, however, two new issues. Boxes in different charts may overlap, and an exact intersection test for two of their images is in general unavailable. We retain the chart labels and allow an error in computing the distance between two compact sets.

Choose a finite collection of coordinate boxes whose interiors cover $M$, by the cover test of Lemma~\ref{lem:compact}. Denote their union by $\BB_0=M$.  A \emph{descendant} of a box is any box obtained from it by successive subdivisions; throughout this process we use the original chart. Even if two boxes represent the same subset of $M$ we regard them as distinct vertices when their labels differ. For nonempty compact sets put
$\dist(A,B)=\min\{d_M(x,y):x\in A,\ y\in B\}$. The vertices of our finite graphs represent coordinate boxes, and an edge $B\to B'$ indicates that the image of $B$ comes sufficiently close to $B'$ to permit a small-error transition. We will keep only boxes belonging to directed cycles, since closed pseudo-orbits must follow such cycles.

\begin{algorithm}[Construction of $\Gamma_n$ and $\BB_n$]\label{alg:boxes}
Given $\psi_f$ and $n\geq1$, perform the following steps at levels $j=1,\ldots,n$. Fix $\xi_j=2^{-j}$.
\begin{enumerate}[(1)]
\item Subdivide each retained box of level $j-1$ into $2^m$ equal closed boxes in its coordinates, repeating the subdivision until, for every resulting box $B$,
\begin{equation}\label{eq:mesh}
             \diam B<\xi_j,\qquad \diam f(B)<\xi_j .
\end{equation}
Use a common number of subdivisions, at least one, found by parallel strict tests. At the first level use all the initial boxes.
\item For each ordered pair $B,B'$ of the resulting boxes compute a dyadic number $a(B,B')$ with
\[
   |a(B,B')-\dist(f(B),B')|<\xi_j/8.
\]
In the graph $\Upsilon_j$ draw the edge $B\to B'$ precisely when $a(B,B')\leq\xi_j/2$.
\item Compute the strongly connected components of $\Upsilon_j$ and retain just the edges and vertices lying on directed cycles. A singleton is retained only if it has a self-loop.  This cycle deletion retains exactly the part of the graph that can occur in a closed walk. Denote the resulting graph by $\Gamma_j$ and the union of its boxes by
$\BB_j$. Its strongly connected components will be called the \emph{box chain components}. (Recall, a strongly connected component is a maximal collection of vertices such that every two can be joined by directed paths in both directions.)
\end{enumerate}
\end{algorithm}

For step (1) the diameters are computable by maximizing continuous distance functions on products of coordinate boxes. Uniform continuity on the finitely many initial boxes proves termination. For step (2) one can, for example, compute finite $\xi_j/32$-approximations of $f(B)$ and $B'$ and take their minimum pairwise distance with error less than $\xi_j/32$. Thus the comparison deciding an edge is between dyadic numbers, including in the equality case.  The tolerance in the edge test avoids having to decide whether two computable compact sets intersect exactly, a condition that need not be decidable from the available oracles. Step (3) is a finite graph calculation, see \cite{Tarjan}.

\begin{lemma}\label{lem:edges}
Every pair with $\dist(f(B),B')\leq\xi_j/4$ gives an edge of $\Upsilon_j$. Conversely, for every edge $B\to B'$ and all
$x\in B$, $y\in B'$ we have
\begin{equation}\label{eq:edge}
  d_M(f(x),y)<3\xi_j.
\end{equation}
\end{lemma}
\begin{proof}
In the first case $a(B,B')<3\xi_j/8$. An edge implies $\dist(f(B),B')<5\xi_j/8$. Adding the two diameters
$\diam f(B)$ and $\diam B'$ proves \eqref{eq:edge}.
\end{proof}

\begin{proposition}\label{prop:outer}
For any diffeomorphism $f$, Algorithm~\ref{alg:boxes} computes, relative to $\psi_f$, a decreasing sequence $\BB_n$ satisfying
\begin{equation}\label{eq:sandwich}
       \CR_f\subset\BB_n\subset\CR_{3\xi_n},\qquad
       \CR_f=\bigcap_{n\geq1}\BB_n,\qquad
       \lim_{n\to\infty}d_H(\BB_n,\CR_f)=0.
\end{equation}
At any fixed level all boxes containing a given $x\in\CR_f$ belong to the same retained component. The same component contains every box containing any point of the orbit of $x$.
\end{proposition}

The first inclusion says that cycle deletion never removes a chain recurrent point. The second says that every retained box consists of points on closed pseudo-orbits whose errors decrease with the mesh.

\begin{proof}
Fix $n$ and let $0<\delta<\min_{1\leq j\leq n}\xi_j/4$. Choose a closed $\delta$-pseudo-orbit through $x\in\CR_f$.
At the first level choose a containing box at each occurrence of a point, using the same label at the two endpoints. All the transitions are edges by Lemma~\ref{lem:edges}. The resulting closed walk survives the deletion in step (3). Repeat with children of the chosen boxes down to level $n$. This argument works for every choice of the boxes, including their ancestors at chart overlaps and at subdivision boundaries.

To see that all boxes containing a fixed $x\in\CR_f$ lie in one component, traverse a sufficiently accurate closed pseudo-orbit through $x$ twice. At the intermediate return to $x$, use any second box label containing $x$, and at the final return use the first label again. Every transition remains an edge, so the resulting closed walk contains both labels. The same argument works at every subdivision level, using the prescribed ancestors of the two boxes. To include the labels along the orbit, note that any finite segment $x,f(x),\ldots,f^k(x)$ can be incorporated into a closed $\delta$-pseudo-orbit: start with a sufficiently accurate closed chain through $x$, repeat it if necessary, and replace its initial segment by the true orbit segment. Uniform continuity controls the error at the join. The labeling argument then puts every box containing any point of this segment in the same component.

Conversely, a retained box lies on a cycle. Starting at any point of that box, choose arbitrary representatives in the
successive boxes, ending at the initial point. By \eqref{eq:edge} this is a closed $3\xi_n$-pseudo-orbit. The first two assertions of \eqref{eq:sandwich} follow. Nestedness holds by subdivision. If Hausdorff convergence failed, a subsequence of points in $\BB_n$ staying a fixed positive distance from $\CR_f$ would have a limit in every $\BB_n$, a contradiction.
\end{proof}

\noindent
In particular, if $C$ is a component of $\Gamma_n$ and $K_C=\bigcup_{B\in C}B$, then $\CR_f\cap K_C$ is compact and
invariant. The nonempty such intersections form a disjoint partition of $\CR_f$. More precisely, let
\begin{equation}\label{eq:openC}
V_C=M\setminus\bigcup\{B:B\text{ is a vertex of } \Upsilon_n,\ B\notin C\}.
\end{equation}
Then $V_C$ is effectively open and $\CR_f\cap K_C=\CR_f\cap V_C$. The latter equality concerns points of $\CR_f$ only. The sets $K_C$ themselves may overlap.

\subsection{A stopping criterion for the chain recurrent set}
The convergence in \eqref{eq:sandwich} gives no computable rate by itself. The boxes provide outer approximations, while periodic points, which are dense in $\CR_f$ for the maps under consideration, provide finite subsets of $\CR_f$. The stopping test compares these two approximations. We now give a stopping criterion which does not require
the hyperbolicity test of the next section. It is a manifold version of the periodic point procedure in
\cite[Section~3.1]{BWhenon}.

\Needspace{6\baselineskip}
\begin{algorithm}[Computing $\Xi_N$ for $\CR_f$]\label{alg:stop}
Let $f\in\AAc(M)$ and set $\eta=2^{-N-3}$.
\begin{enumerate}[(1)]
\item Use Appendix~\ref{sec:app} to compute the periodic points in $\bigcup_{j=1}^k\Fix(f^j)$, for increasing $k$. Denote this finite set by $F_k$. Repetitions in the list are harmless.
\item For all pairs $n,k\geq1$ in parallel test
\begin{equation}\label{eq:stop}
\BB_n\subset\bigcup_{p\in F_k} B(p,\eta).
\end{equation}
\item Upon success, output $\Xi_N=\BB_n$, as a finite union of coordinate boxes.
\end{enumerate}
\end{algorithm}

\begin{proposition}\label{prop:stop}
Algorithm~\ref{alg:stop} halts and satisfies $d_H(\Xi_N,\CR_f)\leq2^{-N}$. In fact, on the promised class $\AAc(M)$, $\CR_f$ is uniformly computable from $\psi_f$ alone.
\end{proposition}

\begin{proof}
All periodic points are hyperbolic. By Corollary~\ref{cor:periodic} the lists in step (1) are computable from $\psi$. Since $\CR_f=\Om_f=\cl{\Per(f)}$, compactness implies that $N(F_k,\eta/2)$ contains $\CR_f$ for some $k$. By
\eqref{eq:sandwich}, \eqref{eq:stop} succeeds for this $k$ and large enough $n$. At termination $\CR_f\subset\BB_n\subset N(\CR_f,\eta)$.

For the last assertion each fixed point of $f^j$ has nonzero local index, as follows from the nonsingularity of $D_pf^j-I$. Use Proposition~\ref{prop:index} to compute from $\psi_f$ alone a finite $\eta$-approximation $F'_k$ to $F_k$, skipping empty lists. Test $\BB_n\subset N(F'_k,3\eta)$ instead. The same argument gives termination and $\BB_n\subset N(\CR_f,4\eta)$.
\end{proof}

There is an important difference between the two parts of this proposition. In the second part we do not obtain the number of points of any given period. Neither covering test certifies that $f$ is Axiom A. The termination proof uses the assumption $f\in\AAc(M)$; the test certifies only the accuracy of its output on that promised class.

{To see where the no cycles condition enters into Algorithm~\ref{alg:stop}, let $f$ be Axiom A and let $x$ be a point on a connecting orbit in a cycle. By following the connecting orbits around the cycle and using chain transitivity within each basic set, one obtains closed $\delta$-pseudo-orbits through $x$ for every $\delta>0$. Hence $x\in\CR_f\setminus\Om_f$. Put $r=d_M(x,\Om_f)>0$. For all $n$ and $k$ we have $x\in\BB_n$ and $d_M(x,F_k)\geq r$ whenever $F_k\neq\varnothing$. Thus \eqref{eq:stop} never holds for $\eta<r$. The test with $F'_k$ also fails whenever
$4\eta<r$. Moreover, any two basic sets in the cycle are chain related. Labeling chains in both directions as in the proof of Proposition~\ref{prop:outer} shows that they belong to the same box chain component at every level. In particular, further subdivision cannot separate these basic sets.}

\section{A finite test for hyperbolicity and shadowing}\label{sec:hyper}

\subsection{Coordinates on the boxes}

In \cite{BWhenon} we used stable and unstable cones to establish hyperbolicity. For general results on cone fields and computational criteria for hyperbolicity see \cite{NewCone,HruskaHyp,Arai,Zgl}. Here we give a closely related test which will also allow us to locate the basic sets. We recall that the usual shadowing lemma gives a true orbit close to a sufficiently accurate pseudo-orbit, see \cite{PS,OPT}. We will need a version in which the accuracy can be verified on a finite graph. In particular we have to control the error independently of the length of a closed walk.

The test will assign coordinates to each box so that the stable coordinates contract forward and the unstable coordinates can be solved backward. These estimates will turn every bi-infinite graph path into a unique true orbit. Let $C$ be a finite strongly connected directed graph, each of whose vertices lies on a cycle. To vertex $i$ associate a coordinate box $B_i$ with chart $\kappa_i$ and coordinate center $c_i$. Fix a splitting $\R^m=\R^s\times\R^u$, $s+u=m$, common to this graph. In the following calculations it is convenient to use the norm
\[
|v|_*=\max\{\|v^s\|_e,\|v^u\|_e\},
 \qquad v=(v^s,v^u)\in\R^s\times\R^u .
\]
The corresponding operator norms, also for maps to a single factor, are denoted by $\|\cdot\|_{\rm sup}$ with the indicated norms on the factors. The choice of Euclidean norm within each factor permits arbitrary orthogonal changes of frame. We continue to subdivide in the original $L^\infty$ coordinates.

Choose invertible rational matrices $L_i$ and positive rational numbers $r$ and $q<1$. Set
\[
 D_r=\{v:|v|_*\leq r\},\qquad
 h_i(v)=\kappa_i^{-1}(c_i+L_iv),\qquad
 F_{ij}=h_j^{-1}\circ f\circ h_i=(F^s_{ij},F^u_{ij}).
\]
The matrices $L_i$ choose local frames intended to approximate the stable and unstable directions. The matrices $A_{ij}$, introduced below, approximate the unstable derivative along an edge and allow us to solve the unstable equation backward. Here $h_i$ is defined on its full coordinate domain. We require $h_i$ to be defined on $D_r$, $B_i\subset h_i(\inte D_r)$ and $f(h_i(D_r))\subset U_j$ for every edge $i\to j$, where $U_j$ is the domain of $\kappa_j$. In particular, $F_{ij}$ need not map $D_r$ into $D_r$.

For each edge choose an invertible rational $u\times u$ matrix $A_{ij}$. With $\pi_u(v)=v^u$, our test consists of the following strict inequalities on each edge.
\begin{align}
 \max\{\|F^s_{ij}(0)\|_e,\ \|A_{ij}^{-1}F^u_{ij}(0)\|_e\}
       &<(1-q)r, \label{eq:offset}\\
 \sup_{v\in D_r}\|D_vF^s_{ij}\|_{\rm sup}&<q,\label{eq:s}\\
 \|A_{ij}^{-1}\|_{\rm sup}+
 \sup_{v\in D_r}\|\pi_u-A_{ij}^{-1}D_vF^u_{ij}\|_{\rm sup}
       &<q.\label{eq:u}
\end{align}
The offset bound \eqref{eq:offset} controls how far the center of one box maps from the center of the next. Inequality \eqref{eq:s} controls forward contraction in the stable coordinates, while \eqref{eq:u} gives the contraction estimate for the backward solution of the unstable coordinates. Whenever a factor has dimension zero, all conditions and terms
involving that factor are omitted. We say that $C$ \emph{passes the test} if the domain conditions and \eqref{eq:offset}--\eqref{eq:u} hold for some such data.

All the tests for fixed rational data are semi-decidable relative to $\psi$. For instance, containment of the image of $D_r$ in $U_j$ is an open cover test. The operator norm is the maximum over the compact unit ball of the norm of the image. Products of closed Euclidean balls of rational radii are computable compact sets, as is seen by approximating the balls with rational grids. We may therefore use Lemma~\ref{lem:compact} after certifying the domains. No decision about equality in a derivative estimate is involved.

\subsection{The orbit associated with a path}

Let $\Sigma_C$ be the space of all bi-infinite paths $\underline i=(i_n)_{n\in\Z}$ in $C$ with the product topology and let $\sigma$ be the left shift. This is a two-sided shift of finite type. It is transitive and its periodic points are dense. Indeed, two admissible words can be joined by a path, and every admissible word can be completed to a closed walk, see also \cite{LM}. (Recall that a sequence of vertices is \emph{admissible} if each successive pair is joined by a directed edge.)

\begin{lemma}\label{lem:path}
Suppose $C$ passes the test. For each $\underline i\in\Sigma_C$ there is a unique $x\in M$ satisfying
\begin{equation}\label{eq:path}
 f^n(x)\in h_{i_n}(D_r),\qquad n\in\Z.
\end{equation}
The map $\Pi_C\colon\Sigma_C\to M$ taking $\underline i$ to $x$ is continuous and satisfies $\Pi_C\circ\sigma=f\circ\Pi_C$. It is computable relative to $\psi$ and the path. In particular, $Y_C=\Pi_C(\Sigma_C)$ is compact and transitive, and $Y_C\subset\cl{\Per(f)}$.
\end{lemma}

\begin{proof}
Fix a path and abbreviate $F_{i_ni_{n+1}}$ and $A_{i_ni_{n+1}}$ by $F_n$ and $A_n$, respectively.  To find an orbit following the path, we solve the stable equations forward and the unstable equations backward. The following operator combines these two directions into a single contraction. On the complete space of sequences $v=(v_n)_{n\in\Z}$ with $\sup_n|v_n|_*\leq r$, equipped with the supremum metric, define
\begin{equation}\label{eq:T}
 \begin{split}
       (\mathcal T v)^s_n&=F^s_{n-1}(v_{n-1}),\\
       (\mathcal T v)^u_n&=v_n^u+A_n^{-1}\big(v_{n+1}^u-F^u_n(v_n)\big).
 \end{split}
\end{equation}
By \eqref{eq:s} the first expression has Lipschitz constant at most $q$. In the second, combine $v_n^u-A_n^{-1}F_n^u(v_n)$ before applying the mean value estimate. Inequality~\eqref{eq:u} then gives the same bound $q$. By \eqref{eq:offset}, $\|\mathcal T0\|_\infty\leq (1-q)r$, so $\mathcal T$ maps the closed ball into itself. Its unique fixed point satisfies $v_{n+1}=F_n(v_n)$, and hence $x=h_{i_0}(v_0)$ satisfies \eqref{eq:path}. Conversely any orbit as in \eqref{eq:path} determines a fixed point.

Uniqueness gives the equivariance. Moreover,
\begin{equation}\label{eq:picard}
               \|\mathcal T^k0-v\|_\infty\leq q^kr.
\end{equation}
The zeroth coordinate of $\mathcal T^k0$ uses only the symbols $i_{-k},\ldots,i_k$. Thus \eqref{eq:picard} and the computability of the finitely many $h_i$ give continuity and the asserted algorithm. If $\sigma^p\underline i=\underline i$, then $f^p(x)=x$, although the least period of $x$ may be a proper divisor of $p$. The remaining assertions follow by compactness, transitivity and density of periodic paths.
\end{proof}

The path determines a unique orbit, but a point of $Y_C$ may have more than one path because the coordinate neighborhoods overlap. We do not require the coding map $\Pi_C$ to be injective.

\begin{lemma}\label{lem:linear}
The set $Y_C$ is hyperbolic with stable and unstable dimensions $s$ and $u$, respectively.
\end{lemma}

\begin{proof}
Along the fixed orbit in Lemma~\ref{lem:path} put $H_n=D_{v_n}F_n$. Consider the linear system
\begin{equation}\label{eq:linear}
  w_{n+1}=H_n w_n .
\end{equation}
The stable subspace will consist of initial vectors with bounded forward solutions, and the unstable subspace of those with bounded backward solutions. The contraction estimate makes these subspaces unique and supplies their exponential bounds. On the space of bounded sequences the linear version of \eqref{eq:T}, with $F_n$ replaced by $H_n$, has norm at most $q$. Consequently the only solution bounded in both directions is zero.

On $n\geq0$ prescribe $w_0^s=a$, use the first line of the linear version of \eqref{eq:T} for $n\geq1$, and the second for $n\geq0$. The resulting affine operator is a contraction. Its fixed point is the unique bounded forward solution with $w_0^s=a$ and depends linearly on $a$. Let $b_k=\sup_{n\geq k}|w_n|_*$. The two lines give
\[
             b_0\leq\max\{\|a\|_e,qb_0\},\qquad b_{k+1}\leq qb_k.
\]
Indeed, for $n\geq k+1$ the stable equation bounds $\|w_n^s\|_e$ by $qb_k$, while the unstable equation bounds $\|w_n^u\|_e$ by $qb_k$. Taking the supremum gives $b_{k+1}\leq qb_k$. Thus $|w_k|_*\leq q^k\|a\|_e$. The initial values of bounded forward solutions form an $s$-dimensional subspace. On $n\leq0$ prescribe $w_0^u=b$ and use the second line only for $n<0$. The analogous supremum argument on the negative half-line gives $|w_{-k}|_*\leq q^k\|b\|_e$. The two subspaces have zero intersection and their dimensions add up to $m$.

Transport by $D_{v_n}h_{i_n}$ gives the splitting in the tangent spaces. These maps and their inverses have uniformly bounded norms on the finitely many compact domains. The two spaces thus consist intrinsically of the vectors having bounded forward, respectively backward, derivatives. In particular they are independent of the choice of path representing $x$ and are $Df$-invariant. The estimates \eqref{eq:hyp} hold with $\lambda=q$ and a fixed constant $C_0$. To see continuity, take $x_j\to x$ in $Y_C$, use one tangent chart near $x$ and pass to convergent subsequences
of the two planes in the appropriate Grassmannians. The estimates pass to the limits for each $k$. By the bounded-orbit characterization and the dimensions, these limits are precisely $E_x^s$ and $E_x^u$.
\end{proof}

\noindent\textit{Relation to the cone criterion.}
We point out the connection with the construction in \cite[Section~3.2]{BWhenon}. For $w'=D_vF_{ij}w$, the
derivative tests give
\[
  \|(w')^s\|_e\leq q|w|_*,\qquad
  \|w^u\|_e\leq q\max\{|w|_*,\|(w')^u\|_e\}.
\]
For the second inequality write $w^u=(\pi_u-A_{ij}^{-1}D_vF^u_{ij})w+A_{ij}^{-1}(w')^u$. If $0\ne w$ and $\|w^s\|_e\leq\|w^u\|_e$, then $\|(w')^u\|_e\geq q^{-1}|w|_*$ and $\|(w')^s\|_e\leq q^2\|(w')^u\|_e$. Thus the unstable cone is mapped strictly inside the unstable cone at the next box, with expansion by at least $q^{-1}$. If instead $0\ne w'$ and $\|(w')^u\|_e\leq\|(w')^s\|_e$, the first inequality gives $|w|_*\geq q^{-1}|w'|_*$ and the second gives $\|w^u\|_e\leq q|w|_*$. This proves the corresponding strict inclusion and expansion for the inverse on stable cones. These estimates are in the chosen frames, which can vary from box to box.

\subsection{Existence of the required coordinates}

We show that the strict tests succeed for sufficiently fine models near a hyperbolic set. The argument uses an adapted norm, cf.\ \cite{Gourmelon}. These adapted norms and frames are used only to show that successful finite rational data exist. The algorithm does not compute the adapted metric; it searches over rational candidates and verifies strict inequalities.

\begin{lemma}\label{lem:exist}
Let $K$ be a nonempty compact hyperbolic invariant set. Consider a sequence of finite graphs whose vertices are subboxes of the fixed initial boxes of Algorithm~\ref{alg:boxes}, in their inherited charts, with centers $p_i= \kappa_i^{-1}(c_i)$. Suppose, as the level goes to infinity, that
\[
 \max_i\diam B_i\longrightarrow0,\qquad
 \max_i d_M(p_i,K)\longrightarrow0,\qquad
 \max_{i\to j}d_M(f(p_i),p_j)\longrightarrow0 .
\]
Then, for all sufficiently large levels, each cyclic strongly connected component passes the test.
\end{lemma}

\begin{proof}
Choose $\lambda<\theta<1$ in \eqref{eq:hyp}. On $E_x^s$ and $E_x^u$ use the inner products whose squared norms are
\begin{equation}\label{eq:adapted}
 |v^s|_{x,s}^2=\sum_{k\geq0}\theta^{-2k}\|D_xf^k v^s\|^2_{f^kx},
 \qquad
 |v^u|_{x,u}^2=\sum_{k\geq0}\theta^{-2k}\|D_xf^{-k} v^u\|^2_{f^{-k}x}.
\end{equation}
The series converge uniformly on the respective unit bundles. Shifting the summation index shows that $Df$ contracts the first norm and $Df^{-1}$ contracts the second by factors at most $\theta$. Use the maximum of these two norms on the direct sum.

For every vertex choose $x_i\in K$ nearest to $p_i$. The initial coordinate boxes are compactly contained in their charts, so $x_i$ belongs to the same chart for sufficiently fine levels. For an edge $i\to j$ we have $d_M(f(x_i),x_j)\to0$ uniformly. The subsets of $K$ of different stable dimensions are disjoint compact sets. Hence the dimension is constant along edges for all sufficiently fine levels. Choose bases at $x_i$ orthonormal for the two inner products in \eqref{eq:adapted}, and let $L_i$ initially be the matrix of their coordinate vectors under
$D_{x_i}\kappa_i$. These matrices and their inverses are uniformly bounded. No continuous choice of the bases is needed.

Fix $\theta<q<1$ rational. At a limiting edge, with $x_j=f(x_i)$, the derivative in these frames at the center has the form
\[
\begin{pmatrix}S&0\\0&U\end{pmatrix},\qquad
 \|S\|_{\rm sup}\leq\theta,\quad
 \|U^{-1}\|_{\rm sup}\leq\theta .
\]
Here and below empty blocks are omitted. For a sufficiently fine edge take $A_{ij}$ provisionally equal to the lower right block of $D_0F_{ij}$. It is invertible. With this choice both left hand sides of \eqref{eq:s} and \eqref{eq:u}, evaluated at zero, are less than $(\theta+q)/2$ at every sufficiently fine level. Indeed, if this failed, choose a sequence of offending edges at increasingly fine levels. After passing to a subsequence, the source and target charts are fixed, the associated points of $K$ converge to $x$ and $f(x)$, and the uniformly bounded adapted frames converge. Their limits are adapted orthonormal frames for the invariant splitting at these points, so the limiting derivative is block diagonal with the displayed bounds, a contradiction. The initial boxes lie compactly inside finitely many chart domains, and the frame matrices and their inverses are uniformly bounded. Thus a sufficiently small common radius keeps all $h_i(D_r)$ in their source charts and all $f(h_i(D_r))$ in the required target charts for sufficiently fine edges. Uniform continuity of the local derivatives, together with the strict margin at the centers, then allows the same positive rational $r$ to satisfy \eqref{eq:s} and \eqref{eq:u} throughout $D_r$.
More explicitly, if no such radius existed, one could take edges at levels tending to infinity and $v$ tending to zero at which a domain or derivative condition fails. The same subsequence argument puts the limiting image in the interior of the target chart and gives the strict bounds at zero, a contradiction.

Keep this $r$ fixed. The coordinate diameters of the boxes tend uniformly to zero, so $B_i\subset h_i(\inte D_r)$ eventually. The errors $F_{ij}(0)$ tend to zero uniformly along edges, and the inverses $A_{ij}^{-1}$ are uniformly bounded. This proves \eqref{eq:offset}. At any one of these finite levels all the conditions are strict on compact domains. Approximate the finitely many $L_i$ and $A_{ij}$ by invertible rational matrices sufficiently closely to preserve the conditions.
\end{proof}

\section{Semi-decidability and the spectral decomposition}\label{sec:test}

\subsection{Identifying the box chain components}

Because the graph allows small errors in its edges, it may contain a component whose boxes contain no chain recurrent point. We must distinguish these extra graph components from those representing actual basic sets. Even when every component passes the test in Section~\ref{sec:hyper}, its shadowing orbits need not lie in the original boxes. We address this point before using the test to count basic sets.

\begin{proposition}\label{prop:identify}
Suppose that every component of $\Gamma_n$ passes the test.
Then
\[
                 \CR_f=\Om_f=\cl{\Per(f)}
\]
is hyperbolic. For every component $C$ with $\Lambda_C=\CR_f\cap K_C\ne\varnothing$ we have
\begin{equation}\label{eq:identify}
           \Lambda_C=Y_C=\inv(K_C,f)\subset\inte K_C .
\end{equation}
The nonempty $\Lambda_C$ are precisely the basic sets and the chain components of $f$.
\end{proposition}

The main point is to show that, for a component containing chain recurrent points, the true orbits produced from symbolic paths do not leave its assigned part of the chain recurrent set, even though they may leave the original boxes.

\begin{proof}
If $x\in\CR_f\cap K_C$, label every $f^j(x)$ by a containing box. By Proposition~\ref{prop:outer} all labels belong to $C$. Every true transition gives an edge, and the actual orbit satisfies \eqref{eq:path} since $B_i\subset h_i(\inte D_r)$. Uniqueness in Lemma~\ref{lem:path} gives $x\in Y_C$. Thus
\begin{equation}\label{eq:twoinc}
 \CR_f\cap K_C\subset Y_C\subset\cl{\Per(f)}\subset\Om_f\subset\CR_f .
\end{equation}
Taking the union gives the first equality of sets in the statement.

The nonempty $\CR_f\cap K_C$ form a finite disjoint partition by compact invariant sets. Each is therefore relatively open in $\CR_f$.  Since $Y_C$ is transitive, if it meets one of these sets it is entirely contained in that set.  Indeed, the intersections of $Y_C$ with the pieces of this finite partition are relatively open and closed invariant subsets of $Y_C$, and transitivity permits only one nonempty such intersection. This proves $Y_C=\Lambda_C$ for every nonempty intersection. A full orbit in $K_C$ admits labels in $C$, so the same uniqueness argument puts it in $Y_C$. For the neighborhood assertion, at level zero the boxes cover $M$. At each subdivision the children cover the retained parents. At $x\in\CR_f$ every box containing $x$ survives, and the finitely many closed boxes not containing $x$ miss a
neighborhood of $x$. Induction gives $x\in\inte K_C$ at the specified level.

Lemma~\ref{lem:linear} gives hyperbolicity on each $\Lambda_C$. The finitely many sets are disjoint and compact, so we have a continuous splitting and uniform estimates on their union. No transitive subset of this union can meet two of the relatively open invariant pieces. This proves the assertion about basic sets. Transitivity gives chain transitivity within each piece. By Proposition~\ref{prop:outer}, two chain related points must belong to the same piece.
\end{proof}

Note a component with $\CR_f\cap K_C=\varnothing$ may still pass the test: its symbolic orbits lie in the enlarged coordinate domains and need not lie in $K_C$. Such components are removed in Algorithm~\ref{alg:basic}.

\begin{remark}[Spectral decomposition]\label{rem:spectral}
For completeness we give the corresponding argument for \eqref{eq:spectral} for an Axiom A map prior to imposing the no
cycles condition, cf.\ \cite{Smale,BowenBook,HPPS}. This is a purely dynamical argument. In a sufficiently fine subdivision of all the initial boxes take just those meeting $\Om_f$. Insert an edge if $\dist(f(B),B')<\delta$ and let the mesh and $\delta$ tend to zero. Every label of a point $x\in\Om_f$ occurs on a closed walk. Indeed, approximate $x$ by a periodic point and follow its orbit, using the prescribed box at $x$ in place of the initial and final labels. The first and last errors can be made less than $\delta$. By repeating the periodic orbit and approximating a finite segment of the orbit of $x$ we see that all labels along that segment occur in the same component. In particular, different labels of $x$ belong to the same component.

Apply Lemma~\ref{lem:exist} with $K=\Om_f$. For a sufficiently fine graph, after deleting noncyclic edges, every component passes the test. Now use the proof of Proposition~\ref{prop:identify} with $\Om_f$ in place of $\CR_f$. The inclusion needed in \eqref{eq:twoinc} is $Y_C\subset\cl{\Per(f)}=\Om_f$. This gives the finite disjoint decomposition into locally maximal transitive sets. The selection of boxes meeting $\Om_f$ in this argument is not used in any algorithm.
\end{remark}

\subsection{Detecting hyperbolicity}

The algorithm searches for a level at which every box chain component admits a finite hyperbolicity certificate. Lemma~\ref{lem:exist} guarantees that the search succeeds on the promised class, while Proposition~\ref{prop:identify} shows that any successful certificate implies the required dynamics.

\begin{algorithm}\label{alg:test}
Given $\psi=(\psi_f,\psi_{Df})$, run the following trials in parallel.
\begin{enumerate}[(1)]
\item For each $n\geq1$ construct $\Gamma_n$ by Algorithm~\ref{alg:boxes}.
\item For each of its components enumerate $s=0,\ldots,m$, $u=m-s$ and the rational data $r,q,L_i,A_{ij}$ in
Section~\ref{sec:hyper}. Test the domain inclusions and \eqref{eq:offset}--\eqref{eq:u}.
\item Halt as soon as all components at a common level pass. Keep this graph and the successful data on every component.
\end{enumerate}
\end{algorithm}

\begin{proof}[Proof of Theorem~\ref{thm:two}]
If $f\in\AAc(M)$, Proposition~\ref{prop:cycles} implies that $\CR_f$ is hyperbolic. By \eqref{eq:mesh}, \eqref{eq:edge} and \eqref{eq:sandwich}, the graphs $\Gamma_n$ satisfy the hypotheses of Lemma~\ref{lem:exist} with $K=\CR_f$. The successful finite rational data at a sufficiently fine level are reached by the parallel search. Conversely, if the machine halts, Proposition~\ref{prop:identify} proves both hyperbolicity of $\Om_f$ and density of periodic points in $\Om_f$. Thus $f$ is Axiom A. Since $\CR_f=\Om_f$, Proposition~\ref{prop:cycles} excludes cycles.
\end{proof}

\begin{remark}
One could also approach hyperbolicity of the chain recurrent set by studying bounded orbits of the derivative, as in \cite{Arai}. The advantage of \eqref{eq:T} for our purposes is that the same calculation supplies the transitive sets in \eqref{eq:identify} and the one-sided orbits used below. We do not assert that the map $\Pi_C$ is finite-to-one or that the boxes form a Markov partition.
\end{remark}

\section{Computing the basic sets and their types}\label{sec:types}

\subsection{Removing components and computing the individual sets}

Fix the output of Algorithm~\ref{alg:test}. Neither the number of strongly connected components before testing nor the number of components which pass the test is by itself a count of the
basic sets. We therefore use two complementary tests for each component: one eventually detects that its intersection with $\CR_f$ is empty, and the other finds a periodic point when the intersection is nonempty.

\begin{algorithm}\label{alg:basic}
For each component $C$ at the successful level $n$, run the following tests in parallel.
\begin{enumerate}[(a)]
\item Search for $j>n$ such that $\BB_j\cap K_C=\varnothing$. If this test succeeds, discard $C$.
\item Search for a periodic point in the effectively open set $V_C$ of \eqref{eq:openC}, using Corollary~\ref{cor:periodic}. If this test succeeds, keep $C$.
\end{enumerate}
When every component has been treated, order the remaining components by their smallest vertex labels. For each such $C$ and precision $N$ compute an ideal set $\Xi_{N,C}$ approximating $\Lambda_C$ as described below.
\end{algorithm}

\begin{proposition}\label{prop:computebasic}
Algorithm~\ref{alg:basic} determines $l$ and the stable and unstable dimensions of each basic set. It computes an ideal set \(\Xi_{N,C}\) satisfying $d_H(\Xi_{N,C},\Lambda_C)\leq 2^{-N}$ uniformly in $\psi,N,C$.
\end{proposition}

\begin{proof}
The disjointness in (a) is tested by strict positivity of the distance between two computable compact sets. Since the $\BB_j$ are nested, this succeeds precisely when $K_C\cap\CR_f$ is empty.
By \eqref{eq:openC}, (b) succeeds precisely when $\Lambda_C$ is nonempty, using relative openness and the density of periodic points. Proposition~\ref{prop:identify} and Lemma~\ref{lem:linear} give the count and dimensions.

To approximate a basic set, we use the fact that every finite admissible word extends to a periodic path. The contraction estimate ensures that paths agreeing on a sufficiently long central word give nearby points. Here are the details. Put $\eta=2^{-N-2}$ and, by increasing $k$, ensure for each $i\in C$ that
\begin{equation}\label{eq:modulus}
 |v-w|_*\leq 2q^kr,\quad v,w\in D_r
     \quad\Longrightarrow\quad d_M(h_i(v),h_i(w))<\eta .
\end{equation}
For each $k$ this is a strict cover test on $D_r\times D_r$, using the union of the two open conditions $|v-w|_*>2q^kr$ and $d_M(h_i(v),h_i(w))<\eta$. Try all $k$ in parallel. Uniform continuity gives success. Enumerate the finite list of admissible words $i_{-k},\ldots,i_k$ in $C$. Close each word to a periodic path by joining the terminal vertex back to the initial one. Compute its image under $\Pi_C$ within $\eta$ by Lemma~\ref{lem:path}. These images are points of $\Lambda_C$. Any two paths agreeing on the word give the same zeroth coordinate of $\mathcal T^k0$. By \eqref{eq:picard} and \eqref{eq:modulus} their images are less than $\eta$ apart. Thus the finite set of computed ideal points is a $2\eta$-approximation. Replacing each ideal point by a coordinate box containing it of diameter less
than $\eta$ gives the required $\Xi_{N,C}$.
\end{proof}

In particular the indices read off from the finite tests do more than classify periodic points. They separate the unions $X_s$, including the possibility $X_s=\varnothing$, and distinguish their constituent basic sets. Taking finite unions gives $\Xi_N$ for $\Om_f$ and $\Xi'_N$ for $J_{\rm sad}$ when the latter is nonempty.

\begin{corollary}\label{cor:bundles}
Relative to $\psi$, one can compute hyperbolicity constants for $\Om_f$ and, given an oracle for $x\in\Om_f$, the spaces $E^s_x$ and $E^u_x$ in any chart about $x$.
\end{corollary}

\begin{proof}
Take $\lambda$ to be the largest of the finitely many successful values of $q$ on the nonempty components. On the corresponding domains $D_r$ compute a common rational upper bound $H>1$ for the norms of $D_vh_i$ and its inverse, using $|\cdot|_*$ and the Riemannian norm. The metric coefficients are computable and these are compact extremum problems. Lemma~\ref{lem:linear} then gives \eqref{eq:hyp} with $C=H^2$.

Locate the component of $x$ by the open tests $x\in V_C$. Represent $D_x\kappa(E^s_x)$ by the Euclidean orthogonal
projection onto it.  This representation avoids choosing a basis for the invariant subspace, which need not vary continuously with $x$. In the compact cube $[-1,1]^{m^2}$ of matrices consider the closed conditions
\[
P=P^{\mathsf t}=P^2,\,\, \operatorname{tr}P=s,\,\,
 \|D_xf^k v\|_{f^kx}\leq H^2\lambda^k\|v\|_x,\,\,
  v=(D_x\kappa)^{-1}Pz,\,\,
  z\in\Q^m,\ k\geq0 .
\]
The complement of their common solution set is effectively open, by enumeration of strict violations. By density and the bounded forward orbit characterization in Lemma~\ref{lem:linear}, the range in tangent coordinates is contained in $E_x^s$ and has dimension $s$. Thus the solution is precisely the desired projection.  As in the singleton cover argument of Lemma~\ref{lem:inverse}, recursive compactness then computes this unique projection. For $E^u_x$ use $f^{-1}$ and $u$.
\end{proof}

\subsection{A computable quantitative shadowing lemma}\label{sub:shadow}

The calculation in Lemma~\ref{lem:path} assigns a true orbit to each path in the graph. For a given pseudo-orbit, its coordinate sequence is not generally a fixed point of the contraction operator. We estimate how far it is from being fixed and use the contraction constant to bound its distance from the unique true orbit. We refer to \cite{PS,OPT} for background on shadowing and periodic shadowing.

\begin{proof}[Proof of Theorem~\ref{thm:four}]
Let $k$ be the level at which Algorithm~\ref{alg:test} succeeds, and let $C$ be the component retained by Algorithm~\ref{alg:basic} for which $\Lambda=\Lambda_C$. Use the charts $h_i$, the radius $r$ and the contraction constant $q$ of this component. Let $H>1$ be the rational upper bound for the operator norms of $D_vh_i$ and $(D_vh_i)^{-1}$ on $D_r$ obtained in Corollary~\ref{cor:bundles}.

Since $B_i\subset h_i(\inte D_r)$ for every $i\in C$, we can compute a common dyadic $\rho>0$ such that
\begin{equation}\label{eq:shadow-tube}
\{z\in M:d_M(z,B_i)\leq\rho\}\subset h_i(\inte D_r)
 \qquad(i\in C).
\end{equation}
Indeed, for $\rho=2^{-j}$, $j\geq1$, test in parallel whether
\[
M=\{z:d_M(z,B_i)>\rho\}\cup h_i(\inte D_r)
   \qquad\text{for every }i\in C.
\]
Both sets on the right are effectively open. Compactness of the finitely many $B_i$ gives success for all sufficiently large $j$. The margin $\rho$ will serve two purposes: it keeps the short geodesics used to compare pseudo-orbit jumps inside a single coordinate domain, and it provides the neighborhood in which the shadowing orbit is unique.
We claim that we may take
\begin{equation}\label{eq:shadow-data}
L=\frac{H^2}{1-q},\qquad
\delta_0=\min\left\{\frac{\xi_k}{4},\frac{\rho}{2L}\right\},
  \qquad \xi_k=2^{-k}.
\end{equation}

Let $(x_n)_{n\in\Z}$ be a $\delta$-pseudo-orbit in $\Lambda$, where $0<\delta\leq\delta_0$. Choose $i_n\in C$ with
$x_n\in B_{i_n}$. Since
\[
\dist(f(B_{i_n}),B_{i_{n+1}})\leq d_M(f(x_n),x_{n+1})
     <\delta\leq\xi_k/4,
\]
Lemma~\ref{lem:edges} gives an edge in $\Upsilon_k$. Its endpoints lie in the same strongly connected component, so the edge survives cycle deletion. Thus $\underline i=(i_n)_{n\in\Z}$ belongs to $\Sigma_C$.

Put $v_n=h_{i_n}^{-1}(x_n)$ and use the abbreviations $F_n$ and $A_n$ of Lemma~\ref{lem:path}. By \eqref{eq:shadow-tube}, $x_{n+1}$ and $f(x_n)$ belong to the same connected chart neighborhood $h_{i_{n+1}}(\inte D_r)$. A minimizing geodesic from $x_{n+1}$ to $f(x_n)$ stays in this neighborhood, since its length is less than $\delta<\rho$ and $x_{n+1}\in B_{i_{n+1}}$. Integrating the derivative of the inverse chart along this geodesic gives
\begin{equation}\label{eq:shadow-jump}
 |F_n(v_n)-v_{n+1}|_*
 \leq H d_M(f(x_n),x_{n+1})\leq H\delta.
\end{equation}
For the operator $\mathcal T$ of \eqref{eq:T} we therefore have
\begin{align*}
 \|(\mathcal T v)^s_n-v_n^s\|_e
    &=\|F_{n-1}^s(v_{n-1})-v_n^s\|_e\leq H\delta,\\
 \|(\mathcal T v)^u_n-v_n^u\|_e
    &=\|A_n^{-1}(v_{n+1}^u-F_n^u(v_n))\|_e\leq qH\delta,
\end{align*}
where we used \eqref{eq:u} in the second line. As before, an estimate for a zero-dimensional factor is omitted. If $w$ is the fixed point of $\mathcal T$, it follows that
\[
 \|w-v\|_\infty
 \leq \|\mathcal T w-\mathcal T v\|_\infty+
      \|\mathcal T v-v\|_\infty
 \leq q\|w-v\|_\infty+H\delta .
\]
By Lemma~\ref{lem:path} and Proposition~\ref{prop:identify}, $y=h_{i_0}(w_0)=\Pi_C(\underline i)$ belongs to $\Lambda$.
Integrating $Dh_{i_n}$ along the segment from $v_n$ to $w_n$ in the convex set $D_r$ gives
\[
  d_M(f^n(y),x_n)\leq H|w_n-v_n|_*
       \leq \frac{H^2}{1-q}\delta=L\delta\leq\rho/2 .
\]
This proves \eqref{eq:shadow-bound}. In particular, substituting \eqref{eq:shadow-data} into \eqref{eq:shadow-intro} gives the explicit choice
\begin{equation}\label{eq:shadow-explicit}
 \boxed{\displaystyle
 \delta(\epsilon)=
   \min\left\{2^{-k-2},\frac{1-q}{2H^2}\min\{\epsilon,\rho\}\right\}.}
\end{equation}

In fact, if $z\in M$ satisfies $d_M(f^n(z),x_n)\leq\rho$ for all $n\in\Z$, then \eqref{eq:shadow-tube} puts its entire orbit in the chart domains of \eqref{eq:path} for the same path $\underline i$. Uniqueness in Lemma~\ref{lem:path} gives $z=y$. If $x_{n+p}=x_n$ for all $n$, then $f^p(y)$ satisfies the same bound and hence equals $y$. Its least period divides $p$ and can be smaller than $p$.

Finally, an oracle for the pseudo-orbit gives, on input $(n,j)$, an ideal point within $2^{-j}$ of $x_n$, uniformly for $n\in\Z$. We need not decide membership of $x_n$ in a closed box to compute $y$. By the uniqueness just proved,
\[
 M\setminus\{y\}=
 \bigcup_{n\in\Z}\{z\in M:d_M(f^n(z),x_n)>\rho\}.
\]
This union is effectively open relative to the given oracles by Lemma~\ref{lem:inverse}. For each $N$ search for an ideal ball of radius $2^{-N}$ which together with this union covers $M$. Its center approximates $y$ within $2^{-N}$. This proves the uniform computability assertion.
\end{proof}

If $f$ is computably $C^1$, the constants in \eqref{eq:shadow-data} are computable without an oracle for $f$.
In particular, a computable pseudo-orbit satisfying the hypothesis of Theorem~\ref{thm:four} has a computable shadowing point.

\subsection{The cyclic decomposition and periodic basic sets}

Let $C$ be one of the retained components of Algorithm~\ref{alg:basic}. The period of $\Lambda_C$ is
\[
 d(\Lambda_C)=\gcd\{p\geq1:\Fix(f^p)\cap\Lambda_C\ne\varnothing\}.
\]
We show that the graph gives the exact period, even though a single periodic path may lose period under $\Pi_C$.

\begin{proposition}\label{prop:mix}
The period $d=d(\Lambda_C)$ is the greatest common divisor of the lengths of the directed cycles in $C$. There is a computable decomposition
\[
\Lambda_C=\Lambda_{C,0}\ \dot\cup\ \cdots\
  \dot\cup\ \Lambda_{C,d-1},
 \quad f(\Lambda_{C,j})=\Lambda_{C,j+1\bmod d},
\]
and $f^d$ is topologically mixing on each $\Lambda_{C,j}$.
\end{proposition}

\begin{proof}
Every closed walk of length $p$ gives a point of $\Fix(f^p)$ in $\Lambda_C$.  
The point need not have least period $p$; this causes no difficulty because the definition of $d(\Lambda_C)$ uses membership in $\Fix(f^p)$, not least periods. Conversely any such point gives a closed walk of length $p$ by choosing its labels periodically. Every closed walk splits into directed cycles. This proves the formula for $d$, which can be evaluated using the finite list of simple cycles.

Choose a vertex $i_*$ and assign to $i$ the residue modulo $d$ of the length of a path from $i_*$ to $i$. Appending a common return path shows that the residue is well defined. Each edge increases it by one. Let $C_j$ consist of the vertices of residue $j$ and put
\[
   \Lambda_{C,j}=\Lambda_C\cap\bigcup_{i\in C_j} B_i .
\]
All labels of a point of $\Lambda_C$ have the same residue, since they have an edge to a common label of its image. Thus the indicated sets are disjoint, compact and cyclically permuted. They are all nonempty since one is nonempty.

For clarity, the space of paths starting at residue $j$ is mixing for $\sigma^d$. Indeed, at any vertex the gcd of lengths of return walks is $d$. To see this, insert any cycle into a walk from that vertex to the cycle and back and compare lengths. Finitely many return lengths already have gcd $d$. After division by $d$, their nonnegative integer combinations contain all large integers, since they represent every residue modulo any one of them and one can then add multiples of that integer. Appending return walks to a fixed connecting path gives all sufficiently large admissible lengths between specified vertices. Applying this observation to the ends of two words gives mixing.

The image of this path space under $\Pi_C$ lies in $\Lambda_C$ and contains $\Lambda_{C,j}$ by actual orbit labeling. It is transitive for $f^d$, so it lies entirely in the relatively open and closed invariant piece $\Lambda_{C,j}$. Hence it equals $\Lambda_{C,j}$ and the latter is mixing for $f^d$. Restricting the words in Proposition~\ref{prop:computebasic} to $i_0\in C_j$ computes this set.
\end{proof}

\begin{corollary}\label{cor:finite}
It is decidable whether $\Lambda_C$ is a periodic orbit. If it is, its least period is $d$ and one can compute all its points.
\end{corollary}

We run two searches in parallel: a common periodic itinerary for the cyclic pieces certifies that the basic set is a periodic orbit, while a cyclic piece of positive diameter certifies that it is not.

\begin{proof}
Search for a closed walk $i_0,\ldots,i_{d-1},i_0$ with $\Lambda_{C,j}\subset h_{i_j}(\inte D_r)$ for every $j$. These inclusions are semi-decidable. If they hold, all points of $\Lambda_{C,0}$ satisfy \eqref{eq:path} for the same repeated walk. Hence there is just one by Lemma~\ref{lem:path}. Conversely a transitive finite set is a single periodic orbit. Its period is $d$, and its true labels give the required walk after choosing the starting point in $\Lambda_{C,0}$. In parallel test whether one of the computable diameters $\diam\Lambda_{C,j}$ is positive.
Exactly one search succeeds. In the finite case the individual pieces are computable singletons.
\end{proof}

If $s=m$, some iterate of $f$ has derivative norm less than $1/2$ on $\Lambda_C$. It contracts distances of all sufficiently close points of $\Lambda_C$ by a fixed factor less than one, by integration along short minimizing geodesics in a neighborhood. Cover $\Lambda_C$ by finitely many sets of this small diameter.
Their successive images under that iterate still cover $\Lambda_C$ and have diameters tending uniformly to zero. Thus the cardinality of $\Lambda_C$ is at most the number of sets in the cover. This gives a sink orbit. Applying the same argument to $f^{-1}$ when $s=0$ gives a source orbit. The remaining indices give saddle periodic orbits or infinite basic sets of saddle type.

\subsection{Attractors and repellers}\label{sub:attract}

We now distinguish the topological type of a basic set from its stable index. Write $\Lambda=\Lambda_C$. To verify attraction we search for a trapping neighborhood.  To rule out attraction, we search for a point of $W^u(\Lambda)\setminus\Lambda$: such a point approaches $\Lambda$ in backward time but does not belong to it. The one-sided construction below makes these witnesses accessible to computation. The following one-sided version of Lemma~\ref{lem:path} is related to the construction of local unstable manifolds by sequences, see \cite{HP,HPPS}.

\begin{lemma}\label{lem:half}
Given a left-infinite path $(i_n)_{n\leq0}$ in $C$ and $b\in\R^u$ with $\|b\|_e\leq r$, there is a unique point $z$ such that
\begin{equation}\label{eq:half}
f^n(z)\in h_{i_n}(D_r)\quad(n\leq0),\qquad
 \pi_u h_{i_0}^{-1}(z)=b.
\end{equation}
This point belongs to $W^u(\Lambda)$ and depends continuously and computably on the path and $b$, relative to $\psi$. There is a corresponding assertion for right-infinite paths, prescribing the stable coordinate and using $W^s(\Lambda)$.
\end{lemma}

\begin{proof}
In \eqref{eq:T} retain the stable equation for $n\leq0$ and the unstable equation for $n<0$. Set the unstable coordinate at zero equal to $b$. The same estimates give a contraction of the closed ball into itself. As in \eqref{eq:picard} its fixed point is computable at time zero by a finite calculation to any given precision. Extend the path to a bi-infinite path. The corresponding two-sided fixed point gives an orbit in $\Lambda$ by \eqref{eq:identify}. Starting both iterations at the zero sequence, the prescribed terminal unstable coordinate first appears at index $0$ after one iteration and can propagate backward by at most one index at each subsequent iteration. Thus after $k$ iterations the approximations agree at all indices $n\leq-k$.
Hence at $-k$ the fixed points differ by at most $2q^kr$ in coordinates. Uniform continuity of the finitely many $h_i$ proves backward convergence to $\Lambda$. For a right-infinite path keep the unstable equation for $n\geq0$ and the stable one for $n>0$, and prescribe the stable coordinate at zero.
\end{proof}

\begin{proposition}\label{prop:attract}
There is an algorithm deciding whether $\Lambda_C$ is an attractor and whether it is a repeller.
\end{proposition}

\begin{proof}
Let $W_C$ be the complement in $M$ of the union of all boxes discarded at levels before $n$ and all boxes of $\Upsilon_n$ outside $C$. This is an effectively open set and
\begin{equation}\label{eq:neigh}
  \Lambda\subset W_C\subset K_C,\qquad
  \inv(K_C,f)=\Lambda .
\end{equation}
Indeed, the earlier discarded boxes together with the final boxes cover $M$, and no discarded box meets $\CR_f$.

\bfstep{The positive test}
Enumerate finite unions $K$ of coordinate boxes. Write $O$ for the union of their individual interiors. Test
\begin{equation}\label{eq:trap}
  \Lambda\subset O,\qquad K\subset W_C,\qquad f(K)\subset O .
\end{equation}
These are strict compact inclusions. If they hold, the maximal invariant set in $K$ is $\Lambda$ by \eqref{eq:neigh}. Since $f(K)\subset\inte K$, it is also $\bigcap_{j\geq0}f^j(K)$. Conversely, if $\Lambda$ is an attractor, forward images of any compact trapping neighborhood defining $\Lambda$ are nested with intersection $\Lambda$. Some such image $K'$ lies in $W_C$ and $f(K')\subset\inte K'$. Since $f(K')\subset\inte K'$ and $f^2(K')\subset\inte f(K')$, choose the boxes sufficiently small that their interiors cover $f(K')\cup\Lambda$, their union $K$ lies in $\inte K'$, and $f(K)$ lies in the union $O$ of their interiors. Then $\Lambda\subset O$, $K\subset W_C$, and $f(K)\subset O$, as required in \eqref{eq:trap}.

\bfstep{The negative test}
Enumerate periodic paths in $C$, restrict them to $n\leq0$ and use all rational $b$ with $\|b\|_e<r$. For the points in
Lemma~\ref{lem:half} test $d_M(z,\Lambda)>0$. If $\Lambda$ is an attractor, every point of $W^u(\Lambda)$ belongs to $\Lambda$, since all sufficiently late backward iterates lie in a trapping neighborhood. Thus success rules out attraction.

We verify that this test succeeds whenever $\Lambda$ is not an attractor. First, if some compact neighborhood $K_0$ of $\Lambda$ had all its nonnegative iterates in $\inte K_C$, then $f^j(K_0)$ would eventually be contained in each neighborhood of $\Lambda$. Otherwise a limit of $f^{j_k}(x_k)$, $x_k\in K_0$, $j_k\to\infty$, outside such an open neighborhood would have its full orbit in $K_C$, contradicting \eqref{eq:neigh}. Take $a\geq1$ with $f^a(K_0)\subset\inte K_0$. By compactness and continuity choose slightly enlarged compact neighborhoods $K_j$ with $K_{j-1}\subset\inte K_j$ for $1\leq j<a$ so close to $K_0$ that $f^a(K_{a-1})\subset\inte K_0$ and
$f^j(K_{a-1})\subset\inte K_C$ for $0\leq j<a$.  Put $T=\bigcup_{j=0}^{a-1}f^j(K_j)$. For $0\leq j<a-1$, the inclusion $K_j\subset\inte K_{j+1}$ gives $f^{j+1}(K_j)\subset\inte f^{j+1}(K_{j+1})\subset\inte T$; for $j=a-1$, we have $f^a(K_{a-1})\subset\inte K_0\subset\inte T$. Hence $f(T)\subset\inte T$. Moreover, $\Lambda\subset T\subset K_C$, so $\inv(T,f)=\Lambda$. Thus $T$ is a trapping neighborhood defining $\Lambda$.

The contrapositive shows that if $\Lambda$ is not an attractor, no neighborhood of $\Lambda$ can remain forever inside the isolating neighborhood under forward iteration. We use first-exit points to obtain a backward orbit that stays near $\Lambda$ but starts outside it. Consequently, in the absence of attraction there are points $x_k$ with $d_M(x_k,\Lambda)\to0$ which eventually leave $\inte K_C$. Choose $\rho>0$ with $\{x:d_M(x,\Lambda)\leq\rho\}\subset W_C$. Let $a_k$ be the first time the orbit of $x_k$ has distance at least $\rho$ from $\Lambda$. Then $a_k\to\infty$. Passing to a subsequence, let $y=\lim_k f^{a_k}(x_k)$ and put $w=f^{-1}(y)$. We have $w\notin\Lambda$, since $y\notin\Lambda$, while every backward iterate of $w$, including $w$ itself, belongs to $K_C$. Choose boxes in $C$ along this half-orbit. True transitions give edges, so $w$ satisfies \eqref{eq:half} for the resulting path and its
terminal unstable coordinate. Every finite terminal word of this path extends to a periodic path. By continuity in
Lemma~\ref{lem:half} and density of the rational terminal coordinates, the negative test finds a point outside $\Lambda$.

Running the two tests in parallel decides attraction. For repulsion use $f^{-1}$ in \eqref{eq:trap} and the right-infinite version of Lemma~\ref{lem:half}. Lemma~\ref{lem:inverse} supplies the required inverse evaluations.
\end{proof}

\begin{proof}[Proof of Theorem~\ref{thm:one}]
Proposition~\ref{prop:stop} computes $\CR_f=\Om_f$. Apply Algorithm~\ref{alg:test} once, independently of the accuracy
requested for the output sets. Proposition~\ref{prop:computebasic} computes the individual basic sets with a fixed ordering and their stable and unstable dimensions. Proposition~\ref{prop:mix} and Corollary~\ref{cor:finite} compute the cyclic pieces and identify the periodic orbits. Proposition~\ref{prop:attract} settles the two remaining questions for each basic set. The unions in \eqref{eq:indices} are now obtained from finite lists with known indices.
\end{proof}

\begin{remark}
The two decisions in Proposition~\ref{prop:attract} are independent. For example, the whole manifold for a transitive Anosov diffeomorphism is both an attractor and a repeller under our convention. A basic set which is neither may consist of a single saddle periodic orbit or may be infinite. The term \emph{saddle type} in \eqref{eq:indices} refers to the tangent splitting, even when the set is an attractor or a repeller.
\end{remark}

\subsection{Computing an individual basic set}

Suppose now that $f$ is Axiom A and may have cycles. What information do we need in order to compute a given basic set $\Lambda$? By Remark~\ref{rem:spectral}, $\Lambda$ is locally maximal. In particular, we can choose finitely many coordinate boxes $K_1,\ldots,K_t$ such that
\begin{equation}\label{eq:local-isolation}
 K=\bigcup_{i=1}^t K_i,\qquad V=\bigcup_{i=1}^t\inte K_i,\qquad
 \Lambda=\inv(K,f)\subset V.
\end{equation}

\begin{proposition}\label{prop:isolated}
Let $f$ be an Axiom A diffeomorphism of $M$ and let $\Lambda$ be a basic set of $f$.
\begin{enumerate}[(i)]
\item Given the boxes in \eqref{eq:local-isolation}, $\Lambda$ is computable relative to $\psi_f$ alone.
\item Given an oracle for $\Lambda$ in the Hausdorff metric and $\psi=(\psi_f,\psi_{Df})$, the conclusions of Theorem~\ref{thm:four} hold for $\Lambda$.
\end{enumerate}
Both assertions are uniform in the given data.
\end{proposition}

\begin{proof}
For (i) observe that
\[
 M\setminus\Lambda=\bigcup_{j\in\Z} f^{-j}(M\setminus K)
\]
is effectively open relative to $\psi_f$, see the proof of Lemma~\ref{lem:inverse}. On the other hand, for an ideal open ball $B$ we have
\[
 \Lambda\cap B\ne\varnothing\quad\Longleftrightarrow\quad
 \Fix(f^n)\cap B\cap\bigcap_{j=0}^{n-1}f^{-j}(V)\ne\varnothing
 \quad\text{for some } n\geq1.
\]
Indeed, periodic points are dense in $\Lambda$, and a periodic orbit contained in $V$ belongs to $\inv(K,f)$. All fixed points of $f^n$ are hyperbolic and hence have nonzero local index. Proposition~\ref{prop:index} therefore allows us to semi-decide the condition on the right using $\psi_f$ alone. Now apply Lemma~\ref{lem:compact}(i) and (iii).

To prove (ii), at level $k$ subdivide all the initial boxes of Algorithm~\ref{alg:boxes} until \eqref{eq:mesh} holds with $\xi_k=2^{-k}$. For each resulting box $B_i$ compute a dyadic approximation to $\dist(B_i,\Lambda)$ with error less than $\xi_k/4$. Keep $B_i$ if the approximation is less than $\xi_k/2$. In particular, we keep every box meeting $\Lambda$. Apply steps (2) and (3) of Algorithm~\ref{alg:boxes} to these boxes.

By transitivity, any two points of $\Lambda$ can be joined in both directions by $\xi_k/4$-chains in $\Lambda$. Hence all boxes meeting $\Lambda$ belong to a single component $C$, by Lemma~\ref{lem:edges}. We find $C$ by verifying, in parallel for each candidate, that every box outside the candidate has positive distance from $\Lambda$. The centers of the boxes we kept have distance less than $2\xi_k$ from $\Lambda$. Thus Lemma~\ref{lem:exist} and \eqref{eq:edge} guarantee that the parallel search for a level and rational data for which $C$ passes the test terminates.

Labeling the orbit of each $x\in\Lambda$ as in the proof of Proposition~\ref{prop:identify} gives $\Lambda\subset Y_C$.
By Lemma~\ref{lem:path}, $Y_C$ is transitive and contained in $\cl{\Per(f)}=\Om_f$. It therefore lies in a single basic set. It follows that $Y_C=\Lambda$. We can now apply the proof of Theorem~\ref{thm:four} to $C$, with the same choices of $L$, $\delta_0$ and $\delta(\epsilon)$ in \eqref{eq:shadow-data} and \eqref{eq:shadow-explicit}.
\end{proof}

In particular, for each fixed Axiom A diffeomorphism $f$ which is computable on points, $\Om_f$ and all its basic sets are computable. Indeed, we may include a choice of the boxes in \eqref{eq:local-isolation} for each of the finitely many basic sets in a program. The same holds for the cyclic components by the separation argument in Corollary~\ref{cor:computable}. This argument is nonuniform in $f$.

\section{The parameter space and examples}\label{sec:parameters}

\subsection{Lower semi-computability of the locus}

The parameter space statement can also be viewed as an effective openness assertion. We give the enumeration explicitly to make clear how to handle edges whose status in a numerical computation may change under perturbation.
Rather than determining the edges separately for each parameter, we use a single finite graph and verify that the required inequalities hold uniformly throughout a closed parameter ball. For related rigorous computations
of hyperbolic parameter regions for H\'enon maps see \cite{Arai,AraiLoops,BWhenon}.

\begin{algorithm}\label{alg:param}
With the notation of \eqref{eq:locus}, enumerate all ideal open balls $B=B(c,2^{-j})$ in $\R^b$, $c\in\mathbb D^b$, $j\in\Z$, whose closed balls $D=\overline B(c,2^{-j})$ are contained in $P$. Use the $L^\infty$ metric in parameter space. For each $D$ proceed as follows.
\begin{enumerate}[(1)]
\item Starting from the fixed cover of $M$, enumerate finite subdivision schemes of the kind used in Algorithm~\ref{alg:boxes}. At each level choose a directed graph on the children and pass only its cyclic vertices to the next subdivision. These are candidate graphs, fixed throughout $D$. They need not coincide with the graphs obtained separately for each parameter: extra edges are allowed, provided the omitted-edge tests ensure that every sufficiently accurate closed pseudo-orbit follows a closed walk in the candidate graphs.
\item 
An omitted edge is a transition that the candidate graph does not allow. The following positive distance margin guarantees that no sufficiently accurate pseudo-orbit can use such a transition, for any parameter in $D$.

For every omitted edge $B_i\to B_j$ in each graph \emph{before} cycle deletion require a positive rational $\gamma_{ij}$, indexed also by the level, such that
\begin{equation}\label{eq:omitted}
 d_M(f_a(x),y)>\gamma_{ij}\qquad
 (a\in D,\ x\in B_i,\ y\in B_j).
\end{equation}
\item On each final cyclic component enumerate common data as in Algorithm~\ref{alg:test}. Require the domain conditions and \eqref{eq:offset}--\eqref{eq:u} for all $a\in D$, using $f_a$ in the definition of $F_{ij}$. When every test succeeds, enumerate the open ball $B$.
\end{enumerate}
All searches, including those over balls and over the rational margins, are run in parallel.
\end{algorithm}

\begin{proof}[Proof of Theorem~\ref{thm:three}]
The parameter balls are computable compact sets after taking their closures. Every test in steps (2) and (3) is a compact cover test in a product including $D$, by joint computability. If the family is given relative to an oracle, these tests and the enumeration are relative to the same oracle.

For a successful trial take $\delta>0$ smaller than the finitely many omitted-edge margins, with any positive $\delta$ if there are no omitted edges. For each $a\in D$ any closed $\delta$-pseudo-orbit follows a closed walk at every level,
since an omitted edge would contradict \eqref{eq:omitted}. The proof of the labeling assertion of Proposition~\ref{prop:outer} applies verbatim. Indeed, it only requires that sufficiently accurate closed pseudo-orbits can be followed in the graphs. In particular every true transition is present before deletion. Proposition~\ref{prop:identify} now gives hyperbolicity of $\CR_{f_a}$ and $\CR_{f_a}=\Om_{f_a}=\cl{\Per(f_a)}$.
Proposition~\ref{prop:cycles} proves $D\subset\AAc_P$.

Conversely, let $a_0\in\AAc_P$. Fix the finite graphs, subdivisions and rational data in a successful run of
Algorithm~\ref{alg:test} at $a_0$. By Lemma~\ref{lem:edges} each omitted edge at level $j$ has distance greater than $\xi_j/4$, so we may choose positive rational margins strictly below these distances. The domain conditions and the inequalities in the last step hold strictly on compact sets. They and the omitted-edge conditions therefore persist on a neighborhood $V\subset P$ of $a_0$, by joint continuity and finiteness. Some ideal ball $B$ contains $a_0$ and satisfies $\overline B\subset V$, by density of dyadic centers. Algorithm~\ref{alg:param} eventually tests the fixed data on this ball. This proves that the enumerated union equals $\AAc_P$.
\end{proof}

\subsection{Examples}

The {following} two examples illustrate why stable index alone does not identify individual basic sets. {We then turn to the role of the derivative oracle in Theorem~\ref{thm:one}.}

\begin{example}[Different basic sets of the same type]\label{ex:torus}
Consider $\T^3=\T^2\times\T^1$, where $\T^k=\R^k/\Z^k$, and
\[
 A=\begin{pmatrix}2&1\\1&1\end{pmatrix},\qquad
 f_a(x,t)=\left(Ax,t+\frac12+a\sin(8\pi t)\right),
 \qquad |a|<\frac1{8\pi}.
\]
This is a computable family in the sense of Theorem~\ref{thm:three}. The circle map is the composition of $g_a(t)=t+a\sin(8\pi t)$ with the half turn, and the two maps commute. For $a\ne0$, $g_a$ is increasing and has just the eight fixed points $j/8$, $0\leq j\leq7$. Each open interval between successive fixed points is invariant under $g_a$ and points in it move strictly monotonically to an endpoint. The half turn interchanges opposite intervals. Hence a sufficiently small neighborhood of any interior point has no return under the circle map, as is seen by considering odd and even iterates separately.

The eigenvalues of $A$ are $(3\pm\sqrt5)/2$. Its rational points are periodic since $A$ permutes the points with any fixed common denominator. Also $A^2$ is mixing. Indeed, for nonzero $k\in\Z^2$ the norm of $(A^{\mathsf t})^{2n}k$ tends to infinity, since the contracting eigenline has irrational slope. Integrating products of characters against Haar measure now gives mixing for trigonometric polynomials, and uniform approximation gives it for continuous functions. Taking functions supported in prescribed open sets proves topological mixing. It follows that the basic sets are exactly
\[
 \Lambda_j=\T^2\times\{j/8,(j+4)/8\},\qquad 0\leq j\leq3 .
\]
\Needspace{10\baselineskip}
Each consists of two mixing pieces for $f_a^2$. At $j/8$ the circle derivative is $1+8\pi a(-1)^j$. Thus for $a>0$ we obtain the following list.
\begin{center}
\begin{tabular}{@{}lcccl@{}}
\toprule
Basic sets & $\dim E^s$ & $\dim E^u$ & Period & Type\\
\midrule
$\Lambda_0,\ \Lambda_2$ & 1 & 2 & 2 & Repellers\\
$\Lambda_1,\ \Lambda_3$ & 2 & 1 & 2 & Attractors\\
\bottomrule
\end{tabular}
\end{center}
For $a<0$ the roles are reversed. All connections outside $\Om_{f_a}$ go from repellers to attractors, so there are no
cycles. At $a=0$ the circle direction is neutral on every periodic orbit. Consequently the locus in this parameter
interval is the interval with the origin removed. In particular $J_{\rm sad}=\Om_{f_a}$ for $a\ne0$, although two of the basic sets are attractors and two are repellers.
\end{example}

\begin{example}[Sinks, sources and saddle points]
On $\T^2$ let $f(x,y)=(g(x),g(y))$, where $g(t)=t+a\sin(2\pi t)$ and $0<a<1/(2\pi)$. The same monotonicity argument shows that the non-wandering set consists of the four fixed points with coordinates in $\{0,1/2\}$. The point $(0,0)$ is a source, $(1/2,1/2)$ is a sink, and the two remaining points are saddles, neither attracting nor repelling. On each connecting orbit at least one coordinate goes from $0$ to $1/2$ and none goes in the reverse direction. There are no cycles. Here the sets $X_0,X_1,X_2$ are all nonempty, and $X_1$ contains two different basic sets.
\end{example}

\begin{proposition}[The derivative oracle and uniformity]\label{prop:oracle}
There is no oracle Turing machine which, for every $C^\infty$ diffeomorphism $f\in\AAc(\T^1)$, computes the number of basic sets of $f$ from the evaluation oracle $\psi_f$ alone.
\end{proposition}

\begin{proof}[\proofname]
Fix a rational $0<a<1/(2\pi)$. On $\T^1$ let $g_0(t)=t+a\sin(2\pi t)$ and, for $0<h<1/2$, put
\[
 g_h(t)=t+a\sin(2\pi t)
 \frac{\sin^2(\pi t)-h^2}{\sin^2(\pi t)+h^2}.
\]
All these maps are smooth diffeomorphisms. In fact, writing $z=\sin^2(\pi t)$, the derivative of the displacement has the two terms
\[
 2\pi a\cos(2\pi t)\frac{z-h^2}{z+h^2}
  +\frac{2\pi a h^2\sin^2(2\pi t)}{(z+h^2)^2}.
\]
The second term is nonnegative and at most $2\pi a$, since $\sin^2(2\pi t)\leq4z$ and $4h^2z\leq(z+h^2)^2$. Thus
$1-2\pi a\leq g_h'\leq1+4\pi a$. The fixed points for $h>0$ are $0,1/2$ and the two solutions of $\sin^2(\pi t)=h^2$. At the first two points the derivative is strictly between zero and one. At the other two points it is greater than one since the first term vanishes and the second is positive. At $h=0$ only $0$ and $1/2$ remain, both hyperbolic. Monotonicity on the complementary intervals shows that all these maps are Axiom A without cycles.

Nevertheless, $\|g_h-g_0\|_\infty\leq2ah$ for the indicated lifts, by $2h\sqrt z\leq z+h^2$. Consequently $(h,t)\mapsto g_h(t)$ is computable even at $h=0$. In parallel test whether $2ah$ is less than half the desired error and whether $h>0$. In the first case approximate $g_0$ within the remaining error, and in the second case use the displayed formula. The family has a common computable modulus in $t$. A uniform computation of the number of basic sets from the evaluation oracle alone would give a computable integer-valued function of $h$ equal to $2$ at zero and $4$ elsewhere. This is impossible since a terminating computation at zero uses only finitely many answers, also valid for sufficiently small positive $h$ when the answers have strict error margins.
\end{proof}

Although $g_h\to g_0$ uniformly as $h\to0^+$, the convergence is not in $C^1$: $g_h'(0)=1-2\pi a$ for $h>0$, whereas $g_0'(0)=1+2\pi a$. {Thus there is no contradiction with Theorem~\ref{thm:one}.} {The two additional fixed points approach zero as $h\to0^+$, in agreement with Proposition~\ref{prop:stop}.}

\subsection{The role of the no cycles condition}\label{sub:cycles}

We first verify the assertion following Theorem~\ref{thm:two}. Fix $f\in\Diff^1(M)$ and cover $M$ by the interiors of finitely many coordinate boxes, each mapped by $f$ into a single chart. The same charts work for all $g$ sufficiently $C^1$ close to $f$. It suffices to give the local expressions of $f$ and their derivatives on these boxes, since we can use the chain rule to pass to any other pair of charts. As in Section~\ref{sub:man}, we may give evaluations on ideal points and moduli of continuity.

Choose the approximations with strict error bounds and the moduli so that the oscillations at the indicated scales are less than half the prescribed errors. A halting computation uses only finitely many of these data. They are also valid for all $g$ sufficiently $C^1$ close to $f$. Thus every semi-decidable subset of $\Diff^1(M)$ is open. In particular, on any manifold admitting an Axiom A diffeomorphism with a cycle, Axiom A alone is not semi-decidable. Similarly, if a machine computes $\Om_f$ uniformly on a given class, its output on input $N$ for these oracles is also a $2^{-N}$-approximation of $\Om_g$ for all sufficiently close $g$ in the class. Consequently $d_H(\Om_f,\Om_g)\leq 2^{1-N}$, which proves continuity on this class, see also \cite{BHW,Weihrauch}.

For the computation of $\Om_f$ it is important that the perturbations under consideration also satisfy Axiom A. In this connection we mention the example of Dankner \cite{Dankner} of an Axiom A diffeomorphism with cycles and a finite non-wandering set. As pointed out by Patterson \cite[pp.~621--622]{Patterson}, this diffeomorphism admits $\Om$-stable approximations with enlarged non-wandering sets. Any additional periodic orbit must leave a fixed neighborhood of the original non-wandering set, since in small disjoint neighborhoods of the finitely many hyperbolic periodic orbits the only full orbits of a nearby map are their continuations, see \cite{HPPS,Robinson}. We give a direct proof of the following result on the two-sphere.

\begin{proposition}\label{prop:cycles-omega}
There is no oracle Turing machine which, for every Axiom A diffeomorphism $f$ of $S^2$, computes $\Om_f$ from
$\psi=(\psi_f,\psi_{Df})$. This holds even if $f$ is $C^\infty$ and $\Om_f$ is finite.
\end{proposition}

\begin{proof}
We use the example of Palis described in \cite[Section~3, Example~3, Figure~3a]{Newhouse}. The flow has two sources, two sinks and two saddles $p_1,p_2$, all hyperbolic. There is a connection from $p_1$ to $p_2$ and one from $p_2$ to $p_1$. The remaining stable branches come from the sources and the remaining unstable branches go to the sinks. Let $U$ be a thin neighborhood of the cycle consisting of two saddle neighborhoods and two strips about the connections. Outside $U$ every point enters a trapping neighborhood of a sink in forward time or of a source in backward time. This property persists under sufficiently small perturbations supported in $U$. Indeed, by compactness of $S^2\setminus U$ it suffices to consider finitely many entrance times.

We may take the vector field smooth and linear near the saddles. To see this, straighten the two invariant curves at each saddle, with the positive $y$-axis incoming and the positive $x$-axis outgoing along the cycle. The equations have the form $\dot x=x a(x,y)$, $\dot y=-y c(x,y)$ with $a,c>0$. By a smooth cutoff replace $a,c$ near the origin by $1,2$, respectively. This preserves the axes and the directions of passage through the four quadrants. The change of the vector field can be made arbitrarily small in the $C^0$ topology by shrinking its support. Thus the preceding finite entrance times still suffice.

After rescaling the coordinates, an orbit entering the linear neighborhood at $(u,1)$, $0<u<1$, leaves at $(1,u^2)$ after time $-\log u$. Let $h_i$ be the transition from the outgoing section at $p_i$ to the incoming section at the next saddle, with subscripts taken modulo two. Then $h_i(0)=0$ and $h_i'(0)<0$. Indeed, in Figure~3a the sector between the two positive axes lies inside the simple closed curve formed by the connections at one saddle and outside at the other. Consequently a point sufficiently close to the connection leaving on the positive side arrives on the negative side. The same side relation holds throughout the strips in $U$, since the change near the saddles preserves the quadrants. Thus a point passing through one saddle neighborhood along the cycle exits at the next saddle on the branch away from the cycle. In particular, no regular point of either connection can be non-wandering. Indeed, orbit segments with both endpoints tending to such a point and lengths tending to infinity would have to stay in $U$. Otherwise, by the uniform bound on the entrance times, one of the endpoints would lie in a trapping neighborhood. Here the first exit and last entry are arbitrarily far in time from the initial and terminal points, respectively, by continuous dependence on the initial point. A return within $U$ is excluded by the side relation. Thus the time-one map $f$ is Axiom A and $\Om_f$ consists of the six equilibria.

In disjoint flow boxes on the two connections replace $h_i$ by $h_i+b$ near zero, where $b>0$ is small. Use the incoming coordinate transported backwards along the flow as transverse coordinate in each flow box. Add a transverse velocity $b\chi(t)$, where $\chi$ is a smooth function of the time coordinate supported in the interior of the box with integral one. Multiply by a smooth cutoff in the transverse coordinate equal to one near zero. Denote the resulting flow by $\varphi^b_t$. Its vector field converges in $C^\infty$ to the original one as $b\to0^+$. The successive passages between incoming sections are given, for small $u>0$, by
\[
 u\longmapsto b+h_i(u^2).
\]
For $0<u\leq b$ the image lies in $[b/2,b]$ and the derivative is bounded in absolute value by $Cb$ with $C$ independent of $b$. The composition of the two passages is a contraction on $[b/2,b]$. Its fixed point gives an attracting closed orbit $\gamma_b$ of period $T_b$. Since each passage near a saddle takes at least $-\log b$ units of time, $T_b\to\infty$.

We verify that there are no other non-wandering points apart from the equilibria and $\gamma_b$. Any orbit leaving $U$ in either time direction belongs to the basin of a sink or, in backward time, to that of a source. For the orbits remaining in $U$ we may take the strips and saddle neighborhoods as thin as needed for the passage formulas. Indeed, after fixing the linear neighborhoods we can apply the finite entrance time argument again to a smaller neighborhood of the cycle. An orbit staying in this neighborhood with infinitely many passages in backward time has all its incoming coordinates in $[b/2,b]$. To see this, each preceding passage gives an upper bound of $b$, and a second preceding passage gives the lower bound $b/2$. Since the iterated images of this interval under the return map shrink to its fixed point, the orbit is $\gamma_b$.  Any regular orbit making infinitely many forward passages around the cycle eventually enters the attracting region of $\gamma_b$. Indeed, if $u_0>0$ is the incoming coordinate of a passage, then the next incoming coordinate, provided the orbit makes another passage, satisfies $0<u_1=b+h_i(u_0^2)\leq b$. The following passage therefore gives $b-Cb^2\leq u_2\leq b$, so $u_2\in[b/2,b]$ for sufficiently small $b$. The contraction of the return map then implies convergence to $\gamma_b$. On the other hand, a regular orbit remaining in the cycle neighborhood for all backward time and making only finitely many passages in backward time must belong to the unstable manifold of one of the saddles.
The corresponding unstable branch meets the next incoming section at $u=b+h_i(0)=b$ and hence converges to $\gamma_b$ in forward time. Since $\gamma_b$ is attracting, every point in its basin outside $\gamma_b$ is wandering. Together with the preceding argument for orbits leaving the cycle neighborhood, this proves that every regular point outside $\gamma_b$ is wandering.

The time-one map of this perturbed flow is not Axiom A, since the whole closed orbit is non-wandering and has a neutral flow direction. To obtain Axiom A diffeomorphisms, let $m=m(b)$ be an integer nearest to $T_b$ and put $t_b=T_b/m$. Then $t_b\to1$. Let $z=(0,1)$ on the incoming section at $p_1$ and let $z_b=(u_b,1)$ be the intersection of $\gamma_b$ with this section. Thus $b/2\leq u_b\leq b$. Use the normalized time coordinate $\theta\in\R/\Z$ on $\gamma_b$ with $\theta(z_b)=0$. We replace the rotation by $1/m$ induced by $\varphi^b_{t_b}$ on $\gamma_b$ by the map
\[
  \theta\longmapsto
  \theta+\frac1m+\epsilon_b\sin(2\pi m\theta),
  \qquad 0<2\pi m\epsilon_b<1.
\]
More precisely, take $g_b(w)=\varphi^b_{t_b+\tau_b(w)}(w)$, where $\tau_b$ is a smooth extension of $T_b\epsilon_b\sin(2\pi m\theta)$ supported in a small tubular neighborhood of $\gamma_b$ disjoint from the equilibria. For each $b$ we can choose $\epsilon_b>0$ so small that the time is greater than $1/2$, $g_b$ is a diffeomorphism and its $C^1$ distance from $\varphi^b_{t_b}$ is less than $b$.

The rotation commutes with the map
$\theta\mapsto\theta+\epsilon_b\sin(2\pi m\theta)$. Consequently the points $j/(2m)$, $0\leq j<2m$, form two orbits of least period $m$. Their tangent multipliers are $(1\pm2\pi m\epsilon_b)^m$. The transverse multiplier is the attracting multiplier of the return map of the flow, since the derivative of the time change contributes only in the flow direction. Thus one orbit is a sink and the other is a saddle. Every other point on $\gamma_b$ tends to the sink and is wandering. Off $\gamma_b$ the wandering points of the flow remain wandering since the iterates of $g_b$ follow the same flow lines with time increments greater than $1/2$. It follows that $g_b$ is Axiom A and $\Om_{g_b}$ consists of the six equilibria and the two new periodic orbits.

Finally $g_b\to f$ in $C^1$, whereas $z_b\in\Om_{g_b}$ converges to $z\notin\Om_f$. Thus
\[
 \liminf_{b\to0^+}d_H(\Om_{g_b},\Om_f)
       \geq d_M(z,\Om_f)>0 .
\]
This contradicts continuity on the class in the statement. In fact, the number of basic sets increases from six to eight.
\end{proof}

\begin{proposition}\label{prop:cycles-family}
There is a computable family $(f_a)_{a\in(-1,2)}$ of diffeomorphisms of $S^2$ as in Theorem~\ref{thm:three} for
which $\{a:f_a\text{ is Axiom A}\}$ is not open.
\end{proposition}

\begin{proof}
The preceding proof gives a sequence of smooth time-one maps $F_j=\varphi^{b_j}_1$, $b_j\to0^+$, converging in $C^\infty$ to the Axiom A diffeomorphism $f$, with no $F_j$ satisfying Axiom A. We explain how to include $f$ and a tail of this sequence in a computable family. This avoids any computability assumption on the vector field in the example of Palis.

Extend each of these maps $F$, viewed as an $\R^3$-valued function, to the cube $[-2,2]^3$ by $\chi(|x|)F(x/|x|)$, putting the extension equal to zero near the origin. Here $\chi$ is a fixed smooth cutoff supported in $(1/2,3/2)$ and equal to one near $1$. The extensions are periodic on the cube and uniformly bounded in $C^6$. Integrating by parts six times in a coordinate of largest frequency, we see that their real Fourier coefficients of frequency $k$ are strictly bounded by
\[
 A(1+\|k\|_\infty)^{-6}
\]
for some integer $A$. Allow each coefficient to vary independently in the corresponding closed interval. The tails with
$\|k\|_\infty>N$ are uniformly bounded in $C^1$ by $CA/N^2$ for a computable constant $C$. Indeed, there are $(2l+1)^3-(2l-1)^3$ frequencies of norm $l\geq1$, and one differentiation introduces a factor of at most $\pi l/2$.

For large $N$ restrict the finitely many remaining coefficients to small closed rational intervals containing the coefficients of
$f$ in their interiors. Since being a diffeomorphism is $C^1$
open, we may choose $N$ and these intervals so that every
resulting series, restricted to $S^2$ and projected radially
onto $S^2$, defines a diffeomorphism. The family still contains
$f$ and all sufficiently large $F_j$. Only finitely many integers
and rationals are needed to specify the intervals.

Finally, the product of these intervals is the image of $[0,1]$ under a computable continuous map. Indeed, on the middle thirds Cantor set use the ternary expansion with digits $0$ and $2$. Distribute these digits, divided by two, among countably many binary expansions using a computable bijection of $\N$ with $\N^2$, and rescale to the given intervals. Extend each coordinate linearly over the complementary intervals. Keeping the first $n$ binary digits of a coordinate and extending linearly gives a computable piecewise linear approximation with error at most $2^{-n}$ times the interval length. Extend by constants to $(-1,2)$. The tail estimate gives joint computability of the resulting maps $f_a$ and their local derivative matrices. Choose $a_j\in[0,1]$ with $f_{a_j}=F_j$. A subsequence converges to some $a\in[0,1]$ with $f_a=f$. Thus the Axiom A locus is not open and in particular is not lower semi-computable.
\end{proof}

\appendix
\section{Computing periodic points of diffeomorphisms}\label{sec:app}

We show how to compute all periodic points of a diffeomorphism when the relevant fixed points are nondegenerate. The result applies beyond the Axiom A setting used in the main text. In particular, we do not assume Axiom A, the no cycles condition or a H\"older bound for the derivative. Let $(M,d_M,S_M)$ be a recursively compact
computable metric space with a compatible computable $C^1$ manifold structure of dimension $m\geq1$, without boundary.
Here we require only effectively open chart domains and ranges, computable charts and inverse charts, and computably $C^1$ transition maps, uniformly in the charts. The metric need not be Riemannian. The coordinate boxes and compact cover tests of Section~\ref{sec:prelim} apply without change.

For $n\geq1$ write
\[
 Z_n=\Fix(f^n)=\{x\in M:f^n(x)=x\},\qquad
 P_n=\{x\in Z_n:f^j(x)\ne x\text{ for }1\leq j<n\}.
\]
Thus $Z_n$ is the disjoint union of the $P_d$ with $d\mid n$. The relevant nondegeneracy assumption is
\begin{equation}\label{eq:nondeg}
  \det(D_xf^n-I_{T_xM})\ne0\qquad(x\in Z_n).
\end{equation}

\subsection{Computable maps}

Condition~\eqref{eq:nondeg} ensures that each fixed point of $f^n$ is isolated. The main issue is to determine effectively when all such points have been found.

\begin{theorem}\label{thm:per1}
Let $f\colon M\to M$ be a computably $C^1$ diffeomorphism. Suppose \eqref{eq:nondeg} holds for every $n\geq1$. Uniformly in $n$, one can compute $N_n=\# Z_n$, a list of oracles for all the distinct points of $Z_n$, and the permutation of this list induced by $f$. In particular, one can compute $P_n$, its cardinality and the number of orbits of least period $n$. For a prescribed $n$ only \eqref{eq:nondeg} at this $n$ is required.
\end{theorem}

A list of oracles means that the machine gives, for one fixed ordering $Z_n=\{x_1,\ldots,x_{N_n}\}$, ideal points $p_{i,k}$ with $d_M(p_{i,k},x_i)<2^{-k}$ for every $k$. The ordering may depend on the input oracle. The corresponding Euclidean problem of computing nonsingular zeros on the unit ball was considered by Gra\c ca and Zhong \cite{GZ}.  More precisely, in \cite[Theorem~4.2]{GZ}, they established the uniform computability of both the exact number and the locations of the zeros of a $C^1$ map on the closed unit ball in $\mathbb{R}^d$, provided that all zeros lie in the interior and the derivative is invertible at each zero. We include a similar proof which accommodates the manifold setting and ensures that fixed points represented in overlapping coordinate charts are counted exactly once.

\begin{proof}
Fix $n$ and let $g=f^n$. For a chart $\kappa\colon U\to V$ put
\begin{equation}\label{eq:disp}
 W=\kappa(U\cap g^{-1}U),\qquad
 F(y)=\kappa(g(\kappa^{-1}(y)))-y,\qquad y\in W.
\end{equation}
The set $W$ is effectively open and $F$ and $DF$ are computable there. If $x\in Z_n\cap U$ and $z=\kappa(x)$, then
\[
 DF(z)=D_x\kappa\,(D_xg-I)\,(D_x\kappa)^{-1}.
\]
This matrix is invertible by \eqref{eq:nondeg}. Each point of $Z_n$ is isolated by the inverse function theorem. Since $Z_n$ is closed in the compact space $M$, it is finite.

\bfstep{Step 1. Isolating a single zero}
Use the maximum norm on $\R^m$ and the induced matrix norm. Enumerate all closed rational cubes $Q=\overline B(c,r)$,
$r>0$, for which $Q\subset W$ has been certified. For each cube, try every invertible rational matrix $A$ and rational
$0<q<1$. Require
\begin{equation}\label{eq:newton}
  \sup_{y\in Q}\|I-A DF(y)\|_{\rm sup}<q,\qquad
   \|AF(c)\|<(1-q)r .
\end{equation}
The first condition is a strict open cover test on $Q$ and the second is a strict comparison of computable reals. The matrix $A$ approximates an inverse derivative, so the map $G$ is a contraction near a nondegenerate zero. The map $G(y)=y-AF(y)$ is $q$-Lipschitz on the convex set $Q$ and
\[
  \|G(y)-c\|\leq q\|y-c\|+\|AF(c)\|<r .
\]
Its unique fixed point $z_Q$ lies in $\inte Q$ and is the unique zero of $F$ in $Q$. Moreover $\|G^j(c)-z_Q\|\leq q^jr$. Application of $\kappa^{-1}$ computes this point in the metric $d_M$.

\bfstep{Step 2. Existence of arbitrarily small isolating cubes}
For a zero $z$ choose a rational invertible $A$ sufficiently close to $DF(z)^{-1}$ that $\|I-A DF(z)\|_{\rm sup}<1/4$.
Choose a convex neighborhood of $z$ whose closure is contained in $W$. After shrinking it if necessary, we have $\|I-A DF\|_{\rm sup}<1/3$. Choose arbitrarily small rational $r>0$ and rational $c$ with $\|c-z\|<r/4$ and $Q$ contained in this neighborhood. Since $\|A DF\|_{\rm sup}\leq4/3$ there,
\[
 \|AF(c)\|=\|AF(c)-AF(z)\|
  \leq(4/3)\|c-z\|<r/3.
\]
Thus \eqref{eq:newton} holds with $q=1/2$. The search for the cubes uses neither $z$ nor a bound for $DF(z)^{-1}$.

\bfstep{Step 3. Certifying the complete list}
Run the tests in parallel over all finite tuples of candidates, including the empty tuple.  The first condition below prevents two cubes from representing the same fixed point; the second ensures that no fixed point lies outside the chosen cubes. For the $i$th candidate put $K_i=\kappa_i^{-1}(Q_i)$ and $O_i=\kappa_i^{-1}(\inte Q_i)$.
In addition to \eqref{eq:newton} require
\begin{equation}\label{eq:global}
  K_i\cap K_j=\varnothing\quad(i\ne j),\qquad
  M=\{x:d_M(g(x),x)>0\}\ \cup\ \bigcup_i O_i.
\end{equation}
For disjointness test strict positivity of $d_M(\kappa_i^{-1}(v),\kappa_j^{-1}(w))$ on $Q_i\times Q_j$. The second test is effective by recursive compactness. It does not require computing a minimum over the complement of the $O_i$.

The finitely many points of $Z_n$ have pairwise disjoint open neighborhoods. By Step 2 and continuity of inverse charts each of these neighborhoods contains a $K_i$ with the corresponding point in $O_i$. This tuple passes \eqref{eq:global}. If $Z_n$ is empty the empty tuple passes. Thus the search terminates. Every successful tuple has exactly one point per cube and exhausts $Z_n$, so its length is $N_n$.

\bfstep{Step 4. Computing the least periods}
Since $f$ commutes with $g$, it maps $Z_n$ into itself, with inverse $f^{n-1}|_{Z_n}$. For each $i$ run the membership tests $f(x_i)\in O_j$ in parallel. Exactly one succeeds, giving $\sigma(i)$ with $f(x_i)=x_{\sigma(i)}$. The length of the cycle of $\sigma$ containing $i$ is the least period of $x_i$.  This avoids comparing computable points for equality. Retain the cycles of length $n$ to obtain $P_n$ and $\#P_n/n$ orbits.
\end{proof}

\subsection{The oracle version and hyperbolic periodic points}

\begin{theorem}\label{thm:per2}
Let $f\colon M\to M$ be a $C^1$ diffeomorphism given by oracles for $f$ and $Df$ together with their moduli of continuity as in Section~\ref{sub:man}, or by evaluation on arbitrary point oracles. Under \eqref{eq:nondeg} a single oracle Turing machine computes $N_n$, oracles for the points of $Z_n$ and the permutation induced by $f$, uniformly in $n$ and the input oracles. It also computes the points and orbits of least period $n$ and their exact counts. For a prescribed $n$ the assumption is required only at this iterate.
\end{theorem}

\begin{proof}
Write $\psi=(\psi_f,\psi_{Df})$. Evaluation on ideal inputs with the supplied moduli gives evaluation on arbitrary oracles by the two-error estimate in Section~\ref{sub:man}. For the matrix oracle first find a compact coordinate box in its open domain containing the input in its interior.

For $x_j=f^j(x)$ choose charts $\kappa_j$ about $x_j$ by open membership tests. When computing \eqref{eq:disp}, take
$\kappa_0=\kappa_n=\kappa$. Set
\[
   H_j=D(\kappa_{j+1}\circ f\circ\kappa_j^{-1})(\kappa_j(x_j)),
   \qquad 0\leq j<n .
\]
The chain rule gives $DF(\kappa(x))=H_{n-1}\cdots H_0-I$. The intermediate changes of charts cancel. All factors are
computable relative to $\psi$ and an oracle for $x$. Consequently all the strict tests in \eqref{eq:newton} and \eqref{eq:global} are semi-decidable relative to $\psi$. As explained in Section~\ref{sub:man}, evaluation on arbitrary point oracles also supplies effective local moduli on compact coordinate boxes, so the compact derivative tests require no additional input bounds.  For example, the first test in \eqref{eq:newton} succeeds when
finitely many enumerated open sets on which the estimate holds cover $Q$. The compactness procedure is fixed and reads an enumeration produced using $\psi$. The termination argument in Theorem~\ref{thm:per1} uses only compactness and \eqref{eq:nondeg}. Since the search exhaustively enumerates the rational isolation data and the global cover certificates, it requires no supplied separation bound, inverse-derivative bound, or number of fixed points. The same contraction iteration and permutation calculation therefore work uniformly relative to $\psi$.
\end{proof}

\begin{corollary}\label{cor:periodic}
If every periodic point of $f$ is hyperbolic, all conclusions of Theorem~\ref{thm:per2} hold. In particular they hold for every Axiom A diffeomorphism, whether or not it has cycles. If the $C^1$ data are computable, the conclusions hold without an oracle.
\end{corollary}

\begin{proof}
If $x\in Z_n$ has least period $p$, write $n=ap$. The derivative $D_xf^n=(D_xf^p)^a$ has eigenvalues $\mu^a$, where $\mu$ ranges over the eigenvalues of $D_xf^p$. Hyperbolicity implies that $|\mu|\ne1$, so $\mu^a\ne1$. For an Axiom A map the periodic orbit belongs to $\Om_f$, and \eqref{eq:hyp} applied to multiples of $p$ proves the required hyperbolicity.
\end{proof}

In fact, \eqref{eq:nondeg} for every $n$ is equivalent to the exclusion of roots of unity among the multipliers of all least period returns. A multiplier of order $a$ at a point of least period $p$ gives the eigenvalue one at iterate $ap$.

\subsection{Computing the fixed set from continuous data}

The preceding algorithms compute individual fixed points and their exact number using derivative information. When only an evaluation oracle is available, we can still compute the fixed-point set in the Hausdorff metric under a nonzero-index assumption, although we do not obtain its exact cardinality. We give the version used in Proposition~\ref{prop:stop}. The local fixed point index of an isolated fixed point of $g$ is the Brouwer degree of $\id-\kappa g\kappa^{-1}$ on a sufficiently small coordinate neighborhood at zero. Our displacement in \eqref{eq:disp} changes this index by the factor $(-1)^m$.

\begin{proposition}\label{prop:index}
Let $f\colon M\to M$ be continuous, given by an evaluation oracle and a modulus of continuity, or by evaluation on arbitrary point oracles. Suppose that for the prescribed $n$ every point of $Z_n$ is isolated and has nonzero local fixed point index for $f^n$. Then emptiness of $Z_n$ is decidable and, when nonempty, $Z_n$ is computable in the Hausdorff metric, uniformly in $n$ relative to these data.
\end{proposition}

\begin{proof}
Put $g=f^n$ and define $W,F$ by \eqref{eq:disp}. Enumerate rational closed boxes $Q\subset W$ such that $0\notin F(\partial Q)$, testing this condition by compactness of the boundary. Compute $\deg(F,\inte Q,0)$ for every such box. For an interval arithmetic approach to computing degree see \cite{FR}. We describe the calculation here to specify the information required of the oracle.

Find a rational $\eta>0$ with $\|F\|>3\eta$ on $\partial Q$. Compute a rational piecewise affine approximation $L$ on a triangulation of $Q$ with $\|L-F\|_\infty<\eta$. To do so, search for a rational mesh so fine that the oscillation on each simplex is less than $\eta/2$, and approximate the vertex values within $\eta/2$. Oscillation is tested on compact products of simplices. Affine interpolation gives the asserted bound, and the straight line homotopy avoids zero on the boundary. Choose a rational $w$ with $\|w\|<\eta$ outside the $L$-images of all lower dimensional faces and all singular top dimensional simplices. This finite union of rational polyhedra has empty interior and membership is decidable by rational linear algebra. Moving the target from zero to $w$ does not cross $L(\partial Q)$. Thus by homotopy invariance and additivity the degree equals the sum of the signs of the linear determinants on the nonsingular simplices whose images contain $w$.

A nonzero degree guarantees a zero in the box. A box containing several zeros may have degree zero, but the nonzero local index assumption ensures that every isolated zero lies in arbitrarily small boxes of nonzero degree.
Keep the boxes of nonzero degree. Each contains a zero. Conversely each fixed point lies in arbitrarily small such
boxes by isolation and the local index hypothesis. Therefore we can semi-decide whether an ideal ball meets $Z_n$ by searching for a retained box whose inverse chart image is contained in that ball. At a nonsingular zero the local degree is the sign of the determinant of the derivative, by homotopy to its linearization on a small box. This explains the application in Proposition~\ref{prop:stop}.

Run the test $M=\{x:d_M(g(x),x)>0\}$ in parallel with a search for a nonempty finite family of ideal balls of radius $2^{-N-1}$, each meeting $Z_n$ and together covering it. The cover is tested by adjoining $M\setminus Z_n$. Compactness guarantees success of one search. In the nonempty case the centers approximate $Z_n$ within $2^{-N-1}$, and passage to ideal sets gives \eqref{eq:output}. This argument supplies no count of the points in an individual ball.
\end{proof}

\noindent\textbf{Declaration of generative AI use.}
The authors used generative AI tools in the development and preparation of this manuscript. ChatGPT assisted in adapting material from the authors' earlier papers, proposing mathematical arguments, and producing an initial LaTeX draft. Microsoft Copilot assisted with critical review of proofs and algorithms, identifying points requiring further justification, and suggesting revisions to the mathematical exposition and organization. The authors reviewed, checked, and revised the AI-assisted material and take full responsibility for the mathematical claims, proofs, originality, and final text.


\begin{thebibliography}{99}
\small
\setlength{\itemsep}{2.5pt}

\bibitem{AC}
Marcelo A. Aguilar and Rodolfo Conde.
Computable structures on topological manifolds.
Preprint, \href{https://arxiv.org/abs/1703.04075}{arXiv:1703.04075}, 2017.

\bibitem{Anosov}
Dmitri V. Anosov.
Geodesic flows on closed Riemannian manifolds of negative curvature.
\emph{Trudy Mat. Inst. Steklov.}, \textbf{90}, 211~pp., 1967.


\bibitem{Aoki}
Nobuo Aoki.
The set of Axiom A diffeomorphisms with no cycles.
\emph{Bol. Soc. Brasil. Mat. (N.S.)}, \textbf{23}(1--2):21--65, 1992.


\bibitem{Arai}
Zin Arai.
On hyperbolic plateaus of the H\'enon map.
\emph{Experiment. Math.}, \textbf{16}(2):181--188, 2007.

\bibitem{AraiLoops}
Zin Arai.
On loops in the hyperbolic locus of the complex H\'enon map and their monodromies.
\emph{Phys. D}, \textbf{334}:133--140, 2016.

\bibitem{Bedford}
Eric Bedford and John Smillie.
Polynomial diffeomorphisms of $\mathbb C^2$: currents, equilibrium measure and hyperbolicity.
\emph{Invent. Math.}, \textbf{103}(1):69--99, 1991.

\bibitem{BBRY}
Ilia Binder, Mark Braverman, Crist\'obal Rojas, and Michael Yampolsky.
Computability of Brolin--Lyubich measure.
\emph{Comm. Math. Phys.}, \textbf{308}(3):743--771, 2011.

\bibitem{BHLZ}
Ilia Binder, Qiandu He, Zhiqiang Li, and Yiwei Zhang.
On computability of equilibrium states.
\emph{Int. Math. Res. Not. IMRN}, \textbf{2025}(6):Paper No. rnaf055, 35~pp., 2025.

\bibitem{BowenMarkov}
Rufus Bowen.
Markov partitions for Axiom A diffeomorphisms.
\emph{Amer. J. Math.}, \textbf{92}(3):725--747, 1970.

\bibitem{BowenBook}
Rufus Bowen.
\emph{Equilibrium States and the Ergodic Theory of Anosov Diffeomorphisms},
volume 470 of \emph{Lecture Notes in Math.}
Springer, Berlin, revised edition, 2008. Edited by Jean-Ren\'e Chazottes,
with a preface by David Ruelle.

\bibitem{BWpoly}
Suzanne Boyd and Christian Wolf.
A dynamical algorithm to compute hyperbolic Julia sets in polynomial time.
In Sudeb Mitra and Zhe Wang, editors, \emph{Topics in Complex Analysis and Dynamics},
volume 851 of \emph{Contemp. Math.}, pages 13--34.
Amer. Math. Soc., Providence, RI, 2026.

\bibitem{BWskew}
Suzanne Boyd and Christian Wolf.
Computability for Axiom A polynomial skew products of $\mathbb C^2$.
Preprint, \href{https://arxiv.org/abs/2508.08033}{arXiv:2508.08033}, 2025.

\bibitem{BWhenon}
Suzanne Boyd and Christian Wolf.
Computability properties of hyperbolic complex H\'enon maps.
Preprint, \href{https://arxiv.org/abs/2605.26306}{arXiv:2605.26306}, 2026.

\bibitem{BHW}
Vasco Brattka, Peter Hertling, and Klaus Weihrauch.
A tutorial on computable analysis.
In \emph{New Computational Paradigms}, pages 425--491.
Springer, New York, 2008.

\bibitem{Brav}
Mark Braverman.
Hyperbolic Julia sets are poly-time computable.
\emph{Electron. Notes Theor. Comput. Sci.}, \textbf{120}:17--30, 2005.

\bibitem{BY}
Mark Braverman and Michael Yampolsky.
Non-computable Julia sets.
\emph{J. Amer. Math. Soc.}, \textbf{19}(3):551--578, 2006.

\bibitem{BYbook}
Mark Braverman and Michael Yampolsky.
\emph{Computability of Julia Sets}, volume 23 of
\emph{Algorithms and Computation in Mathematics}.
Springer, Berlin, 2009.

\bibitem{BDSWY}
Michael Burr, Suddhasattwa Das, Christian Wolf, and Yun Yang.
Computability of topological pressure on compact shift spaces beyond finite type.
\emph{Nonlinearity}, \textbf{35}(8):4250--4282, 2022.

\bibitem{BSW}
Michael A. Burr, Martin Schmoll, and Christian Wolf.
On the computability of rotation sets and their entropies.
\emph{Ergodic Theory Dynam. Systems}, \textbf{40}(2):367--401, 2020.

\bibitem{BurrWolf}
Michael Burr and Christian Wolf.
Computability in dynamical systems.
In \emph{Recent Developments in Fractal Geometry and Dynamical Systems},
volume 797 of \emph{Contemp. Math.}, pages 85--98.
Amer. Math. Soc., Providence, RI, 2024.

\bibitem{CKO}
Dana C'Julio, Bernd Krauskopf, and Hinke M. Osinga.
Computing parametrised large intersection sets of 1D invariant manifolds:
a tool for blender detection.
\emph{Numer. Algorithms}, \textbf{96}:1079--1108, 2024.
\href{https://doi.org/10.1007/s11075-024-01812-0}{doi:10.1007/s11075-024-01812-0}.

\bibitem{Conley}
Charles C. Conley.
\emph{Isolated Invariant Sets and the Morse Index},
volume 38 of \emph{CBMS Regional Conf. Ser. in Math.}
Amer. Math. Soc., Providence, RI, 1978.

\bibitem{Dankner}
Alan Dankner.
Axiom A dynamical systems, cycles and stability.
\emph{Topology}, \textbf{19}(2):163--177, 1980.

\bibitem{DellnitzHohmann}
Michael Dellnitz and Andreas Hohmann.
A subdivision algorithm for the computation of unstable manifolds and global attractors.
\emph{Numer. Math.}, \textbf{75}(3):293--317, 1997.

\bibitem{DJ}
Michael Dellnitz and Oliver Junge.
Set oriented numerical methods for dynamical systems.
In \emph{Handbook of Dynamical Systems}, Vol.~2, pages 221--264.
North-Holland, Amsterdam, 2002.

\bibitem{DeMarco}
Laura DeMarco and Suzanne Lynch Hruska.
Axiom A polynomial skew products of $\mathbb C^2$ and their postcritical sets.
\emph{Ergodic Theory Dynam. Systems}, \textbf{28}(6):1749--1779, 2008.
Erratum, \emph{ibid.}, \textbf{31}(2):631--636, 2011.

\bibitem{Fisher}
Todd Fisher.
Trivial centralizers for Axiom A diffeomorphisms.
\emph{Nonlinearity}, \textbf{21}(11):2505--2517, 2008.

\bibitem{FR}
Peter Franek and Stefan Ratschan.
Effective topological degree computation based on interval arithmetic.
\emph{Math. Comp.}, \textbf{84}(293):1265--1290, 2015.

\bibitem{GHR}
Stefano Galatolo, Mathieu Hoyrup, and Crist\'obal Rojas.
Dynamics and abstract computability: computing invariant measures.
\emph{Discrete Contin. Dyn. Syst.}, \textbf{29}(1):193--212, 2011.

\bibitem{Gourmelon}
Nikolaz Gourmelon.
Adapted metrics for dominated splittings.
\emph{Ergodic Theory Dynam. Systems}, \textbf{27}(6):\allowbreak 1839--1849, 2007.

\bibitem{GRZ}
Daniel S. Gra\c{c}a, Crist\'obal Rojas, and Ning Zhong.
Computing geometric Lorenz attractors with arbitrary precision.
\emph{Trans. Amer. Math. Soc.}, \textbf{370}(4):2955--2970, 2018.

\bibitem{GZ}
Daniel S. Gra\c{c}a and Ning Zhong.
The set of hyperbolic equilibria and of invertible zeros on the unit ball is computable.
\emph{Theoret. Comput. Sci.}, \textbf{895}:48--54, 2021.

\bibitem{GBZ}
Daniel S. Gra\c{c}a, Ning Zhong, and Jorge Buescu.
Computability, noncomputability, and hyperbolic systems.
\emph{Appl. Math. Comput.}, \textbf{219}(6):3039--3054, 2012.

\bibitem{Hayashi}
Shuhei Hayashi.
Diffeomorphisms in $\mathcal{F}^1(M)$ satisfy Axiom A.
\emph{Ergodic Theory Dynam. Systems}, \textbf{12}(2):233--253, 1992.

\bibitem{HPPS}
Morris W. Hirsch, Jacob Palis, Charles C. Pugh, and Michael Shub.
Neighborhoods of hyperbolic sets.
\emph{Invent. Math.}, \textbf{9}:121--134, 1970.

\bibitem{HP}
Morris W. Hirsch and Charles C. Pugh.
Stable manifolds and hyperbolic sets.
In \emph{Global Analysis} (Berkeley, CA, 1968), volume 14 of
\emph{Proc. Sympos. Pure Math.}, pages 133--163.
Amer. Math. Soc., Providence, RI, 1970.

\bibitem{HKOS}
Stefanie Hittmeyer, Bernd Krauskopf, Hinke M. Osinga, and Katsutoshi Shinohara.
How to identify a hyperbolic set as a blender.
\emph{Discrete Contin. Dyn. Syst.}, \textbf{40}(12):6815--6836, 2020.
\href{https://doi.org/10.3934/dcds.2020295}{doi:10.3934/dcds.2020295}.

\bibitem{HruskaHyp}
Suzanne Lynch Hruska.
A numerical method for constructing the hyperbolic structure of complex H\'enon mappings.
\emph{Found. Comput. Math.}, \textbf{6}(4):427--455, 2006.

\bibitem{HruskaModels}
Suzanne Lynch Hruska.
Rigorous numerical models for the dynamics of complex H\'enon mappings on their chain recurrent sets.
\emph{Discrete Contin. Dyn. Syst.}, \textbf{15}(2):529--558, 2006.

\bibitem{IS}
Zvonko Iljazovi\'c and Igor Su\v{s}i\'c.
Semicomputable manifolds in computable topological spaces.
\emph{J. Complexity}, \textbf{45}:83--114, 2018.

\bibitem{Jonsson}
Mattias Jonsson.
Dynamics of polynomial skew products on $\mathbb C^2$.
\emph{Math. Ann.}, \textbf{314}(3):403--447, 1999.

\bibitem{LM}
Douglas Lind and Brian Marcus.
\emph{An Introduction to Symbolic Dynamics and Coding}.
Cambridge University Press, Cambridge, second edition, 2021.

\bibitem{Newhouse}
Sheldon E. Newhouse.
Hyperbolic limit sets.
\emph{Trans. Amer. Math. Soc.}, \textbf{167}:125--150, 1972.

\bibitem{NewCone}
Sheldon E. Newhouse.
Cone-fields, domination, and hyperbolicity.
In Michael Brin, Boris Hasselblatt, and Yakov Pesin, editors,
\emph{Modern Dynamical Systems and Applications}, pages 419--432.
Cambridge University Press, Cambridge, 2004.

\bibitem{OsingaFoCM}
Hinke M. Osinga.
\href{https://focm2026.univie.ac.at/?page_id=1822}{`Fingerprints' of wild chaos}.
Plenary lecture, Foundations of Computational Mathematics (FoCM 2026),
University of Vienna, Vienna, Austria, July 16, 2026.

\bibitem{Osip}
George Osipenko.
Construction of attractors and filtrations.
In \emph{Conley Index Theory} (Warsaw, 1997), volume 47 of
\emph{Banach Center Publ.}, pages 173--192.
Polish Acad. Sci., Warsaw, 1999.

\bibitem{Osipenko2003}
George Osipenko.
Symbolic image, hyperbolicity, and structural stability.
\emph{J. Dynam. Differential Equations}, \textbf{15}(2--3):427--450, 2003.
\href{https://doi.org/10.1023/B:JODY.0000009742.70460.f2}{doi:10.1023/B:JODY.\allowbreak 0000009742.70460.f2}.

\bibitem{OPT}
Alexey V. Osipov, Sergei Yu. Pilyugin, and Sergey B. Tikhomirov.
Periodic shadowing and $\Omega$-stability.
\emph{Regul. Chaotic Dyn.}, \textbf{15}(2--3):404--417, 2010.

\bibitem{PalisOmega}
Jacob Palis.
On the $C^1$ $\Omega$-stability conjecture.
\emph{Inst. Hautes \'Etudes Sci. Publ. Math.}, \textbf{66}:211--215, 1987.

\bibitem{Patterson}
S. E. Patterson.
$\Omega$-stability is not dense in Axiom A.
\emph{Ergodic Theory Dynam. Systems}, \textbf{8}(4):621--632, 1988.

\bibitem{Pauly}
Arno Pauly.
On the topological aspects of the theory of represented spaces.
\emph{Computability}, \textbf{5}(2):159--180, 2016.

\bibitem{PS}
Sergei Yu. Pilyugin and Kazuhiro Sakai.
\emph{Shadowing and Hyperbolicity}, volume 2193 of \emph{Lecture Notes in Math.}
Springer, Cham, 2017.

\bibitem{Ret}
Robert Rettinger.
A fast algorithm for Julia sets of hyperbolic rational functions.
\emph{Electron. Notes Theor. Comput. Sci.}, \textbf{120}:145--157, 2005.

\bibitem{Robinson}
Clark Robinson.
\emph{Dynamical Systems: Stability, Symbolic Dynamics, and Chaos}.
CRC Press, Boca Raton, FL, second edition, 1999.

\bibitem{Shub}
M.~Shub,
\textit{Stabilit\'e globale des syst\`emes dynamiques},
Ast\'erisque \textbf{56} (1978), 1--224.

\bibitem{Sinai}
Yakov G. Sinai.
Markov partitions and $C$-diffeomorphisms.
\emph{Funct. Anal. Appl.}, \textbf{2}(1):61--82, 1968.

\bibitem{Smale}
Stephen Smale.
Differentiable dynamical systems.
\emph{Bull. Amer. Math. Soc.}, \textbf{73}(6):747--817, 1967.

\bibitem{SmaleOmega}
Stephen Smale.
The $\Omega$-stability theorem.
In \emph{Global Analysis} (Berkeley, CA, 1968), volume 14 of
\emph{Proc. Sympos. Pure Math.}, pages 289--297.
Amer. Math. Soc., Providence, RI, 1970.

\bibitem{Tarjan}
Robert Tarjan.
Depth-first search and linear graph algorithms.
\emph{SIAM J. Comput.}, \textbf{1}(2):146--160, 1972.

\bibitem{Weihrauch}
Klaus Weihrauch.
\emph{Computable Analysis: An Introduction}.
Texts in Theoretical Computer Science. An EATCS Series.
Springer, Berlin, 2000.

\bibitem{Zgl}
Daniel Wilczak.
Uniformly hyperbolic attractor of the Smale--Williams type for a Poincar\'e map in the Kuznetsov system.
\emph{SIAM J. Appl. Dyn. Syst.}, \textbf{9}(4):1263--1283, 2010.

\end{thebibliography}
\end{document}